\documentclass[11pt,a4paper]{article}
\usepackage[utf8]{inputenc}
\usepackage[T1]{fontenc}
\usepackage[margin=3cm]{geometry}
\usepackage{amsmath,amssymb,amsthm,graphicx,booktabs,tikz,xcolor}
\usepackage{float}
\usepackage{multirow}
\floatstyle{ruled}\newfloat{algorithm}{ht}{loa}\floatname{algorithm}{Algorithm}
\numberwithin{equation}{section}

\newcommand{\R}{\mathbb{R}}
\newcommand{\dx}{\,dx}
\newcommand{\ds}{\,ds}
\newcommand{\chit}{\chi_\tau}
\newcommand{\omt}{\omega_\tau}
\newcommand{\G}{G^\tau_\psi}
\newcommand{\Gz}{G^0_\psi}
\newcommand{\grad}{\operatorname{grad}}
\newcommand{\one}{\mathbf{1}}

\newcommand{\cubesketch}{%
  \draw[thick] (0,0) rectangle (1,1);
  \draw[thick] (0,1)--(0.4,1.3)--(1.4,1.3)--(1,1);
  \draw[thick] (1,0)--(1.4,0.3)--(1.4,1.3);
  \draw[dashed] (0,0)--(0.4,0.3)--(1.4,0.3);
  \draw[dashed] (0.4,0.3)--(0.4,1.3);
  \fill[blue!55] (0.12,0.39)--(0.28,0.51)--(0.28,0.91)--(0.12,0.79)--cycle;
  \draw[<-] (0.10,0.62)--(-0.35,0.62) node[left] {$u=0$};
  \node[left] at (-0.35,0.86) {$\Sigma_0$};}

\providecommand{\bmhead}[1]{\section*{#1}}

\usepackage[hidelinks]{hyperref}
\newtheorem{theorem}{Theorem}[section]
\newtheorem{lemma}[theorem]{Lemma}
\newtheorem{corollary}[theorem]{Corollary}
\theoremstyle{definition}
\newtheorem{definition}[theorem]{Definition}
\newtheorem{assumption}[theorem]{Assumption}
\theoremstyle{remark}
\newtheorem{remark}[theorem]{Remark}

\title{A Riemannian view on topology optimization}
\author{Volker H. Schulz\\ \small Trier University, Department of Mathematics, 54286 Trier, Germany}
\date{}

\newcommand{\rtdeclarations}{\bmhead{Code availability}
The code that produced the numerical results, together with the output of the runs, is
available at \url{https://gitlab.uni-trier.de/schulzv/riemannian_topology}.}

\begin{document}
\maketitle

\begin{abstract}
Level set methods based on the topological derivative, density methods such as mirror
descent, and Newton-type methods for topology optimization are usually presented
separately. We derive them from one setting. The density is
written as a smooth function of a level set function, with a parameter for the width of the
transition, and the level set functions are equipped with a
Riemannian metric. In this metric the gradient is, up to the sign, the derivative of the
objective with respect to the density. The gradient
method in this metric is mirror descent. When the transition becomes sharp, its steps produce
the designs of the level set method of Amstutz and Andr\"a, and the metric becomes a metric
on normal velocities of the interface, as in shape optimization. Newton's method in the
same setting, followed along decreasing values of the parameter, is a second order method
whose unknown is a level set function. This Newton path method is tested on heat conduction
with two materials in three dimensions. For a benchmark with a heat source in the volume it needs ten to nineteen times fewer
multigrid cycles than the level set method for conductivity ratios of $10^{-4}$ and below.
For a current collector, whose load is distributed over a face, it is at least seven times
cheaper for ratios of $10^{-2}$ and below. On a mesh with $256^3$ cells it needs nearly as many Newton iterations as on $128^3$, and a run takes at most $23$ minutes on a laptop graphics processor.

\end{abstract}

\section{Introduction}\label{sec:intro}

Topology optimization asks which part $\Omega$ of a given domain $D$ should be filled with
material such that an objective is minimal. The methods for this problem come in families
that are usually presented separately. Level set methods based on the topological derivative
\cite{SokolowskiZochowski1999}, above all the method of Amstutz and Andr\"a
\cite{AmstutzAndrae2006}, describe $\Omega$ as the set where a function $\psi$ is negative and
update $\psi$ with the topological derivative (Section~\ref{sec:sharp}). Density methods replace the characteristic
function of $\Omega$ by a density with values in $[0,1]$; one of them, the SiMPL method
\cite{KeithKimLazarovSurowiec2025}, is mirror descent with an entropy (Section~\ref{sec:gradmeth}). Newton-type methods
exist for smoothed optimality conditions \cite{Amstutz2010Newton,AmstutzLaurain2013}, for
problems in which the design enters the right-hand side of the state equation, and as
interior point methods with a logarithmic barrier \cite{MaarSchulz2000,HoppePetrovaSchulz2002}.
In optimal control, a Newton method without smoothing was given recently for bang-bang
problems \cite{WachsmuthWachsmuth2025signum}. For the level set methods based on the
topological derivative, however, Newton's method is regarded as not available
\cite[Remark~3.3]{BaeckBlauthLeithaeuserPinnauSturm2025}.

This paper places these methods in one setting and obtains from it a Newton method whose
unknown is a level set function. The density is written as
\[
  \rho=\chi_\tau(\psi):=\frac{1}{1+e^{\psi/\tau}}
\]
with a parameter $\tau>0$, a relaxed characteristic function of the level set function
$\psi$, and the level set functions carry the scalar product
\[
  G^\tau_\psi(\varphi,\eta)=\frac1\tau\int_D\rho\,(1-\rho)\,\varphi\,\eta\,dx .
\]
It depends on the point $\psi$ and is in this sense a Riemannian metric. The objective $j$
enters through its derivatives with respect to the density. Its first derivative is
represented by a function $g(\rho)$ on $D$, the \emph{density gradient}:
\[
  dj(\rho)[\delta]=\int_D g(\rho)\,\delta\,dx\qquad\text{for all variations $\delta$ of the density,}
\]
and its second derivative in the same way by an operator $H(\rho)$, the \emph{density
Hessian}. At a design with the values $0$ and $1$ the density gradient is the topological
derivative, with the sign changed in the material (Section~\ref{sec:sharp}).
We obtain three
results.

\emph{First result: the gradient is the density gradient, up to the sign.} With respect to the metric
$G^\tau$, the gradient of the objective as a function of $\psi$ is $-g(\rho)$ on all of $D$,
not only near the interface (Theorem~\ref{thm:grad}). The gradient method in this metric is
therefore mirror descent, and the auxiliary variable of mirror descent is the level set
function, up to a constant factor (Section~\ref{sec:gradmeth}). That mirror descent is a
gradient method in a Riemannian metric is known
\cite{RaskuttiMukherjee2015,AlvarezBolteBrahic2004}; new is that its variable is a level set
function.

\emph{Second result: the sharp limit is the level set method.} For $\tau\to0$ and a fixed
smooth $\psi$ whose gradient does not vanish on its zero set, the metric tends to the form
\[
  G^0_\psi(\varphi,\eta)=\int_{\{\psi=0\}}\frac{\varphi\,\eta}{|\nabla\psi|}\,ds
\]
(Theorem~\ref{thm:limit}). This is a weighted $L^2$ metric on the normal velocities of the
interface, of the type used for shape optimization in \cite{Schulz2014}. The weight
$1/|\nabla\psi|$ is the one in the formula for the derivative with respect to a level set
function \cite{Amstutz2011OMS,Laurain2018}. On the interface $-g(\rho)$ is the shape gradient
in this metric (Theorem~\ref{cor:shape}), and away from the interface the gradients for
$\tau>0$ tend, up to the sign, to the topological derivative (Section~\ref{sec:sharp}). For
sharp designs, that is, with the characteristic function of $\{\psi<0\}$ in place of
$\chi_\tau(\psi)$, the gradient steps give the same designs as the steps of the method of Amstutz and Andr\"a
(Theorem~\ref{prop:aa}), and with step length one those of the threshold method of C\'ea,
Gioan and Michel \cite{CeaGioanMichel1973}.

\emph{Third result: a Newton method for level set functions.} We add to the objective the
entropy $E(\rho)=\int_D\rho\ln\rho+(1-\rho)\ln(1-\rho)\,dx$ with the factor $\tau$. With a volume
constraint, the first order optimality conditions of $j+\tau E$ say that $\psi$ equals
$g(\rho)$ up to a constant, the multiplier (equation~\eqref{eq:path}). With the characteristic
function of $\{\psi<0\}$ in place of $\chi_\tau(\psi)$, this
is the optimality condition on which the method of Amstutz and Andr\"a is built. Newton's
method for these conditions has the operator
$N_\tau(\psi)\varphi=\varphi+H(\rho)[\rho(1-\rho)\varphi/\tau]$.
Solving the
conditions for a decreasing sequence of values of $\tau$, each time starting from the
previous solution, gives the \emph{Newton path method}. Table~\ref{tab:methods} in
Section~\ref{sec:methods} collects the methods and their places in this setting.

The work closest to the Newton path method is \cite{WachsmuthWachsmuth2025signum}, a Newton
method without smoothing for optimal control problems whose control is the signum of a
function $w$ and enters the right-hand side of the state equation; the source identification problem analyzed in \cite{Amstutz2011OMS} is of this kind. Its
authors prove that the signum function is continuously Fr\'echet differentiable at functions
whose gradient does not vanish on their zero set, and that Newton's method converges locally
superlinearly. In our reading $w$ is a level set function, this derivative is $2\,G^0_\psi$,
and their Newton operator is, formally, $N_\tau$ with the weight replaced by its limit. For
problems of this kind with a regular interface their method needs no smoothing, and we claim
no advantage. In topology optimization the design usually enters the coefficient of the state
equation, a volume constraint is present, and the topology changes during the iteration; at
such a change the gradient of the level set function vanishes on its zero set, and the sharp
Newton operator is not defined (Remark~\ref{rem:newton}). The Newton path method is made for
these problems.

The Newton methods of \cite{Amstutz2010Newton,AmstutzLaurain2013} solve the same optimality
condition with other smoothings by Newton's method in the density, and interior point methods
for topology optimization
\cite{MaarSchulz2000,HoppePetrovaSchulz2002,PapadopoulosFarrellSurowiec2021} use the
logarithmic barrier in place of the entropy. Phase field methods
\cite{BourdinChambolle2003,BlankFarshbafGarckeStyles2014} also work with a relaxed density
and a small parameter, but they regularize the problem by the perimeter of the interface, a
task which is left to a filter here, and move the phase field by a gradient flow in a fixed
metric.

We test the Newton path method on heat conduction with two materials in three dimensions,
with the design in the coefficient of the state equation, on meshes with $128^3$ and $256^3$
cells. All linear systems are solved by conjugate gradients with a multigrid preconditioner
that runs on the graphics processor of a laptop computer, where a complete run takes between
twenty seconds on the coarser mesh and $23$ minutes on the finer one. We vary the contrast $\gamma_0$, the ratio of the two
conductivities, compare with the method of Amstutz and Andr\"a, and count the multigrid
cycles needed to reach a common value of the objective. For a benchmark with a heat source
in the whole cube the Newton path method is cheaper from $\gamma_0=10^{-2}$ on, ten to
nineteen times for $\gamma_0\le10^{-4}$. For a current collector, whose inflow is distributed
over a face, it is cheaper for all contrasts; the computed design is a hollow horn on a
plate. On the finer mesh it needs nearly the same number of Newton iterations. For a load
concentrated on a small patch the method of Amstutz and Andr\"a is cheaper. We compare with
this level set method only.

\section{Topology optimization in a Riemannian setting}\label{sec:riem}

Let $D\subset\R^d$ be a bounded domain, the hold-all. A design is a
density $\rho:D\to[0,1]$; the value $1$ means material and $0$ means void. Designs of interest are characteristic
functions of sets; intermediate values are admitted, as usual, to obtain a problem on a convex
set. We consider
\begin{equation}\label{eq:problem}
  \min_{\rho}\ j(\rho)\qquad\text{subject to}\quad 0\le\rho\le 1,\quad \int_D\rho\dx = V ,
\end{equation}
with a given volume $0<V<|D|$. Usually the objective involves a state variable that solves a
partial differential equation. For ease of presentation we assume that all such structure is
contained implicitly in the mapping $j$. The problem of Section~\ref{sec:model} shows how
this is done. We need a gradient of $j$, hence differentiability in a Hilbert space, and we
need this gradient to be bounded, because it will serve as a direction for bounded level set functions (Theorem~\ref{thm:grad}).

\begin{assumption}\label{ass:j}
The function $j$ is continuously differentiable on a neighborhood of the set of densities
$\{\rho\in L^2(D):\ 0\le\rho\le1\}$ in $L^2(D)$. Since $L^2(D)$ is a Hilbert space, the derivative $dj(\rho)$
has a Riesz representative $g(\rho)\in L^2(D)$, defined by
\[
  dj(\rho)[\delta] =: \int_D g(\rho)\,\delta\dx \qquad\text{for all }\delta\in L^2(D) .
\]
In addition we assume that for every density $0\le\rho\le1$ the function $g(\rho)$ is essentially bounded, that is, $g(\rho)\in L^\infty(D)\subset L^2(D)$.
\end{assumption}

We call $g$ the \emph{density gradient}: it is the gradient of $j$ with respect to the
density in the scalar product of $L^2(D)$, as opposed to the gradients with respect to the
level set function introduced below. At a characteristic function it gives the
topological derivative \cite{Amstutz2011SMO,AmstutzDapognyFerrer2018}; see the end of
Section~\ref{sec:sharp} and Section~\ref{sec:model}.

\subsection{Level set functions as coordinates}

Level set methods describe a set by a function $\psi:D\to\R$ via $\Omega_\psi:=\{x\in D:\ \psi(x)<0\}$. The characteristic function of $\Omega_\psi$ does not depend differentiably on $\psi$. We therefore relax this
description with a parameter $\tau>0$.

\begin{definition}\label{def:chi}
For $\tau>0$ and $\psi\in L^\infty(D)$ we define the relaxed characteristic function $\chit$,
the logistic function as in \cite{BertrandEpenoy2002}, by
\[
  \chit(\psi) := \frac{1}{1+e^{\psi/\tau}} .
\]
In addition we write $\chi_0(\psi)$ for the characteristic function of $\Omega_\psi$:
\[
  \chi_0(\psi)(x) := \begin{cases} 1 & \text{if }\psi(x)<0,\\ 0 & \text{if }\psi(x)\ge0 . \end{cases}
\]
\end{definition}

The function $\chi_0(\psi)$ is defined by these two cases, not by setting $\tau=0$ in the
formula for $\chit(\psi)$. It is the limit of $\chit(\psi)$ for $\tau\to0$: pointwise
wherever $\psi\ne0$, because $e^{\psi/\tau}$ tends to $0$ where $\psi<0$ and to $\infty$ where
$\psi>0$, and in $L^2(D)$ if the set $\{\psi=0\}$ has measure zero, by dominated convergence.
When we speak of the case $\tau=0$ of an equation or of a method, we mean that the sharp
design $\rho=\chi_0(\psi)$ is used in place of the relaxed design $\rho=\chit(\psi)$; no other
occurrence of $\tau$ is set to zero. The weight and the metric introduced below contain the
factor $1/\tau$; for them Section~\ref{sec:sharp} determines the limit for $\tau\to0$.

For every $\tau>0$ we have $\chit(\psi)>\frac12$ exactly where $\psi<0$, so that the relaxed
and the sharp design describe the same set $\Omega_\psi$. The same function, with $-\psi/\tau$ as the variable, is used in the mirror descent
method SiMPL \cite{KeithKimLazarovSurowiec2025}; see
Section~\ref{sec:methods}. Other smoothed step functions are used in \cite{Amstutz2010Newton,AmstutzLaurain2013}.

The strategy of this paper is to replace the density in problem \eqref{eq:problem} by the
relaxed characteristic function of a level set function, $\rho=\chit(\psi)$. The mapping
$\psi\mapsto\chit(\psi)$ is a bijection from $L^\infty(D)$ onto the densities that are bounded
away from $0$ and $1$; this is why we take $\psi$ in $L^\infty(D)$. The unknown is then a level
set function, as in level set methods, the bounds $0\le\rho\le1$ hold automatically, and we are
led to the problem
\begin{equation}\label{eq:problem-psi}
  \min_{\psi\in L^\infty(D)}\ j\bigl(\chit(\psi)\bigr)\qquad\text{subject to}\quad \int_D\chit(\psi)\dx = V .
\end{equation}
It has the same infimum as problem \eqref{eq:problem}, since the densities bounded away from
$0$ and $1$ are dense in the feasible set with respect to the norm of $L^2(D)$, in which $j$
is continuous. It need not be attained; see Section~\ref{sec:grad}.

\begin{figure}[ht]
\centering
\includegraphics[width=0.85\textwidth]{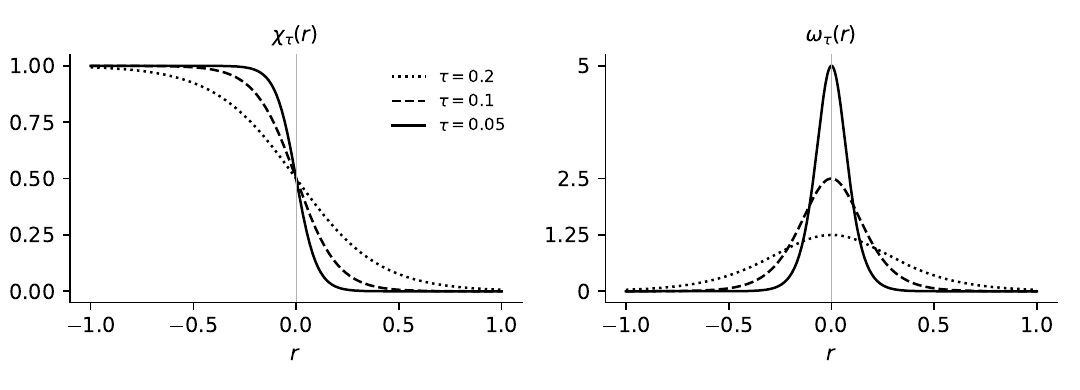}
\caption{The relaxed characteristic function $\chit$ and the weight $\omt$ as functions of
the real argument $r$. Each peak has a width of the order $\tau$, the height $1/(4\tau)$ and
the area one.}
\label{fig:weight}
\end{figure}

To differentiate $j(\chit(\psi))$ by the chain rule we need the derivative of the design with
respect to the level set function. It is
\begin{equation}\label{eq:dchi}
  \frac{d}{dt}\Big|_{t=0}\chit(\psi+t\varphi) = -\,\omt(\psi)\,\varphi
  \qquad\text{with the weight}\quad
  \omt(\psi) := \frac1\tau\,\chit(\psi)\bigl(1-\chit(\psi)\bigr) .
\end{equation}
Both $\chit$ and $\omt$ act pointwise: the value at a point $x$ depends only on the number
$r=\psi(x)$. As functions of this real argument,
\[
  \chit(r) = \frac{1}{1+e^{r/\tau}},\qquad
  \omt(r) = -\chit'(r) = \frac1\tau\,\frac{e^{r/\tau}}{(1+e^{r/\tau})^2}
  \;\le\; \frac1\tau\,e^{-|r|/\tau} .
\]
The weight is a peak at $r=0$ that becomes narrower and higher as $\tau$ decreases
(Figure~\ref{fig:weight}).

To optimize with respect to $\psi$ we need gradients and hence a scalar product for the
variations of $\psi$. With the scalar product of $L^2(D)$, which we used for the density in
Assumption~\ref{ass:j}, every gradient with respect to $\psi$ would carry the factor
$\omt(\psi)$ by \eqref{eq:dchi} and would be exponentially small away from the interface; a gradient step would then change
$\psi$ only in a thin layer around the interface, and the design could hardly change
elsewhere. We
therefore put the weight into the scalar product, where it cancels this factor.

\begin{definition}\label{def:metric}
For $\tau>0$, $\psi\in L^\infty(D)$ and $\varphi,\eta\in L^\infty(D)$ let
\[
  \G(\varphi,\eta) := \int_D \omt(\psi)\,\varphi\,\eta\dx .
\]
\end{definition}

Since $\omt(r)$ is even and decreasing in $|r|$ with $\omt(0)=1/(4\tau)$,
\[
  \omt\bigl(\|\psi\|_{L^\infty}\bigr)\,\|\varphi\|_{L^2}^2 \;\le\; \G(\varphi,\varphi)
  \;\le\; \frac{1}{4\tau}\,\|\varphi\|_{L^2}^2 ,
\]
so $\G$ is a scalar product, and for fixed $\psi$ and $\tau$ its norm is equivalent to the norm
of $L^2(D)$.
The scalar product $\G$
depends on the point $\psi$, so $G^\tau$ is a Riemannian metric on the space of level set
functions. We use the term in the following sense: the manifold is the linear space
$L^\infty(D)$, and only the scalar product varies with the point.\footnote{In terms of the density
$\rho=\chit(\psi)$ and its variation $\delta\rho=-\omt(\psi)\varphi$ from \eqref{eq:dchi} we have
$\G(\varphi,\varphi)=\tau\int_D\delta\rho^2/(\rho(1-\rho))\dx$. This is $\tau$ times the
Fisher--Rao metric, a Hessian Riemannian metric \cite{AlvarezBolteBrahic2004}.}

The gradient of a function $F$ at $\psi$ with respect to $G^\tau$ is the function
$\grad F(\psi)\in L^\infty(D)$ with
\[
  dF(\psi)[\varphi] = \G\bigl(\grad F(\psi),\varphi\bigr)\qquad\text{for all }\varphi\in L^\infty(D) .
\]
The norm of $\G$ is weaker than the norm of $L^\infty(D)$, so such a function need not exist;
for the functions considered below its existence is part of Theorem~\ref{thm:grad} and
Corollary~\ref{cor:gradPhi}. 

\subsection{Gradients, the entropy and the central path}\label{sec:grad}

The objective of problem \eqref{eq:problem-psi} is $J_\tau(\psi) := j(\chit(\psi))$. The metric
was chosen such that the gradient of the objective carries no weight.

\begin{theorem}\label{thm:grad}
Let $\tau>0$ and $\psi\in L^\infty(D)$. The gradient of $J_\tau$ with respect to the metric
$G^\tau$ is
\[
  \grad J_\tau(\psi) = -\,g\bigl(\chit(\psi)\bigr) .
\]
\end{theorem}

\begin{proof}
Let $\rho=\chit(\psi)$. By the chain rule and \eqref{eq:dchi}, for all $\varphi\in L^\infty(D)$,
\[
  dJ_\tau(\psi)[\varphi] = \int_D g(\rho)\,\bigl(-\omt(\psi)\varphi\bigr)\dx = \G(-g(\rho),\varphi). \qedhere
\]
\end{proof}
The sign comes from the convention that $\psi<0$ means material.

We keep the volume constraint as an equality constraint with a Lagrange multiplier and do
not restrict the metric to the constraint set. The constraint is $c(\psi)=0$ with
$c(\psi):=\int_D\chit(\psi)\dx-V$. By \eqref{eq:dchi}, $dc(\psi)[\varphi]=-\int_D\omt(\psi)\varphi\dx$,
so the gradient of the constraint is
\begin{equation}\label{eq:gradc}
  \grad c(\psi) = -\one ,
\end{equation}
where $\one$ denotes the constant function with the value one on $D$.

Both $J_\tau$ and $c$ are continuously differentiable on $L^\infty(D)$, and $dc(\psi)\neq0$.
Hence the Lagrange multiplier rule holds at every local solution $\psi$ of problem
\eqref{eq:problem-psi}: there is a number $\lambda\in\R$ with
\[
  \grad J_\tau(\psi) + \lambda\,\grad c(\psi) = 0 .
\]
These are the first order necessary optimality conditions of problem \eqref{eq:problem-psi},
and they show a difficulty. By Theorem~\ref{thm:grad} and equation~\eqref{eq:gradc} they read
$g(\chit(\psi))=-\lambda\one$, that is, the density gradient is constant. This is the optimality condition of problem \eqref{eq:problem} for a density
strictly between $0$ and $1$. In topology optimization one expects solutions that take only the
values $0$ and $1$. Such a density is not of the form $\chit(\psi)$ with a bounded $\psi$. If all solutions of
problem \eqref{eq:problem} are of this kind, problem \eqref{eq:problem-psi} has no solution. We
therefore add to the objective a small term that keeps the
minimizer away from the values $0$ and $1$, so that it is again of the form $\chit(\psi)$. We
take the entropy of \cite{BertrandEpenoy2002},
\[
  E(\rho) := \int_D h(\rho)\dx ,\qquad h(r) := r\ln r + (1-r)\ln(1-r) ,\quad h(0):=h(1):=0 .
\]
The entropy fits the substitution $\rho=\chit(\psi)$: the derivative of its
integrand is $h'(\rho)=\ln(\rho/(1-\rho))=-\psi/\tau$. For this reason we weight it with the same
parameter $\tau$ that appears in $\chit$ and consider
\[
  \Phi_\tau(\psi) := J_\tau(\psi) + \tau\,E(\chit(\psi)) .
\]
The term changes the objective by little: since $-|D|\ln2\le E(\rho)\le0$ for all densities $0\le\rho\le1$, we have
$|\Phi_\tau(\psi)-J_\tau(\psi)|\le\tau|D|\ln 2$ for all $\psi$. The gradient of $\Phi_\tau$ is
again explicit.

\begin{corollary}\label{cor:gradPhi}
Under the assumptions of Theorem~\ref{thm:grad},
\[
  \grad\Phi_\tau(\psi) = \psi - g\bigl(\chit(\psi)\bigr) .
\]
\end{corollary}

\begin{proof}
Since $h'(\rho)=-\psi/\tau$ for $\rho=\chit(\psi)$, we have\\
$d(\tau E\circ\chit)(\psi)[\varphi]=\int_D(-\psi)(-\omt(\psi)\varphi)\dx=\G(\psi,\varphi)$. The
claim follows with Theorem~\ref{thm:grad}.
\end{proof}

We now minimize $\Phi_\tau$ subject to the volume constraint $c(\psi)=0$. As before, at every
local solution there is a number $\lambda\in\R$ with
$\grad\Phi_\tau(\psi)+\lambda\,\grad c(\psi)=0$. With
Corollary~\ref{cor:gradPhi} and equation~\eqref{eq:gradc} these first order necessary optimality
conditions are
\begin{equation}\label{eq:path}
  \psi = g\bigl(\chit(\psi)\bigr) + \lambda\one,\qquad \int_D\chit(\psi)\dx = V .
\end{equation}
We call the first equation the stationarity condition. It says that at a solution the level
set function is the density gradient, shifted by a constant. To see what this means, we
compare it with the known optimality condition for sharp designs. The stationarity
condition contains $\tau$ only through the density $\chit(\psi)$, so it can be written down
for the sharp case $\tau=0$, with the density $\rho=\chi_0(\psi)$. Inserting
$\psi=g(\rho)+\lambda\one$ into the definition of $\Omega_\psi$ gives
$\Omega_\psi=\{x\in D:\ g(\rho)(x)+\lambda<0\}$. Since $\Omega_\psi$ is the material, this implies
\begin{equation}\label{eq:opt-sharp}
  g(\rho)+\lambda<0\quad\text{in the material},\qquad g(\rho)+\lambda\ge0\quad\text{in the void} .
\end{equation}
Up to the strict inequality, and with the multiplier of the volume constraint added, this is the known first order optimality condition for sharp designs \cite[Proposition~1.1]{CeaGioanMichel1973}: at every solution of problem
\eqref{eq:problem} that is a characteristic function there is a number $\lambda$, the
multiplier of the volume constraint, such that \eqref{eq:opt-sharp} holds almost everywhere
with $\le$ in place of $<$; the level set method of Section~\ref{sec:gradmeth} is built on this condition.

The function $\Phi_\tau$ is $j+\tau E$ written in the coordinate $\psi$. The next lemma shows
that nothing is lost by this coordinate.

\begin{lemma}\label{lem:interior}
Let $\tau>0$. Every local minimizer of $j+\tau E$ over the feasible set of problem
\eqref{eq:problem}, local with respect to the norm of $L^2(D)$ or of $L^\infty(D)$, is bounded
away from $0$ and $1$ and hence of the form $\chit(\psi)$ with $\psi\in L^\infty(D)$.
\end{lemma}

\begin{proof}[Sketch of the proof]
The derivative $h'(r)=\ln(r/(1-r))$ is unbounded at $r=0$ and $r=1$, while $g(\rho)$ is bounded
by Assumption~\ref{ass:j}. Choose $b\in(0,1)$ such that the set where $\rho\ge b$ has positive
measure, and $\varepsilon<b$ with $2\|g(\rho)\|_{L^\infty}+\tau h'(\varepsilon)-\tau h'(b)<0$. If the
set where $\rho<\varepsilon$ had positive measure, moving a small amount of volume from the
first set to the second would decrease $j+\tau E$, since $h$ is convex. The same argument
applies at $1$.
\end{proof}

So the conditions \eqref{eq:path} are the first order necessary optimality conditions of the
problem to minimize $j+\tau E$ over the feasible set of problem \eqref{eq:problem}. A minimizer
exists if $j$ is weakly lower semicontinuous, which is the case for the problem of Section~\ref{sec:model}; designs with the values $0$ and $1$ can then be expected only in the
limit $\tau\to0$. If $j$ is convex, it is weakly lower semicontinuous and $j+\tau E$ is strictly
convex; then the conditions \eqref{eq:path} are also sufficient and have exactly one
solution $(\psi_\tau,\lambda_\tau)$ for each $\tau>0$. We call this family the
\emph{central path}, as in interior point methods
\cite{MaarSchulz2000,HoppePetrovaSchulz2002}, where a logarithmic barrier
takes the place of the entropy. By the bound on $E$, the value
$j(\chit(\psi_\tau))$ exceeds the infimum of problem \eqref{eq:problem} by at most
$\tau|D|\ln2$. For nonconvex $j$ a path is a branch
of solutions of \eqref{eq:path} that depends continuously on $\tau$.

\subsection{The sharp limit of the metric}\label{sec:sharp}

Level set methods work with sharp interfaces, that is, with $\tau=0$. To compare with them
we need to know what becomes of the metric in the limit $\tau\to0$. We keep the level set function
$\psi$ fixed and smooth and let $\tau\to0$; only the density $\chit(\psi)$ becomes sharp.
The peak $\omt(r)$ of Figure~\ref{fig:weight} has the area one, and by its exponential bound
this area concentrates at $r=0$ for $\tau\to0$: the integral of $\omt$ outside any interval
around $r=0$ tends to zero. So $\omt(\psi)$ is a smeared-out delta function of the level set
function. Such functions are used in level set methods to compute surface integrals
\cite[Section~1.5]{OsherFedkiw2003}: the limit is an integral over the interface with the
factor $1/|\nabla\psi|$, because the layer that carries the weight is thick where $\psi$ is
flat. The limit form of the following theorem itself appears in \cite{WachsmuthWachsmuth2025signum} as the
derivative of the signum function; see Remark~\ref{rem:newton}. What is new is the reading of this formula
as the limit of the metric $G^\tau$.
We write $\bar D$ for the closure of $D$ in $\R^d$ and
$C(\bar D)$, $C^2(\bar D)$ for the functions that are continuous, respectively twice
continuously differentiable, up to the boundary.

\begin{theorem}\label{thm:limit}
Let $\psi\in C^2(\bar D)$ and assume that its zero set, the interface $\Gamma:=\{x\in\bar D:\psi(x)=0\}$, is
contained in $D$ and that $\nabla\psi\neq0$ on $\Gamma$. Then for all
$\varphi,\eta\in C(\bar D)$
\[
  \lim_{\tau\to0}\G(\varphi,\eta) = \Gz(\varphi,\eta) := \int_\Gamma\frac{\varphi\,\eta}{|\nabla\psi|}\ds ,
\]
where $ds$ denotes the surface measure on $\Gamma$.
\end{theorem}

\begin{proof}
Let $\delta>0$ be so small that the closure of $U_\delta:=\{x\in\bar D:\ |\psi(x)|<\delta\}$ is
contained in $D$ and $|\nabla\psi|\ge c>0$ on $U_\delta$. Outside $U_\delta$ we have
$\omt(\psi)\le\tau^{-1}e^{-\delta/\tau}\to0$. In $U_\delta$ we take the value $r=\psi(x)$ as the variable of integration; it runs from
$-\delta$ in the material to $\delta$ in the void. With the level sets $\Gamma_r:=\{x\in\bar D:\ \psi(x)=r\}$, the coarea formula, a
curvilinear version of Fubini's theorem, gives
\[
  \int_{U_\delta}\omt(\psi)\,\varphi\,\eta\dx = \int_{-\delta}^{\delta}\omt(r)\,m(r)\,dr,
  \qquad m(r):=\int_{\Gamma_r}\frac{\varphi\,\eta}{|\nabla\psi|}\ds .
\]
The level sets $\Gamma_r$ are the images of $\Gamma=\Gamma_0$ under the flow of
$\nabla\psi/|\nabla\psi|^2$, so $m$ is bounded on $(-\delta,\delta)$ and continuous at $r=0$. Since the peak $\omt$ concentrates
at $r=0$, the right-hand side tends to $m(0)=\Gz(\varphi,\eta)$.
\end{proof}

The limit $\Gz$ is not a scalar product: it is only positive semidefinite, since
$\Gz(\varphi,\varphi)=0$ for every function $\varphi$ that vanishes on the interface $\Gamma$,
even if $\varphi$ does not vanish elsewhere in $D$. In terms of shapes it means the following. Let $n:=\nabla\psi/|\nabla\psi|$ be the
outer normal of $\Omega_\psi$ on $\Gamma$. If $\psi$ is changed to $\psi+t\varphi$, a point
$x+t\alpha_\varphi n$ of the new zero set, $x\in\Gamma$, satisfies $\alpha_\varphi\,|\nabla\psi|+\varphi=0$ to first
order. So the interface moves with the normal velocity $\alpha_\varphi:=-\varphi/|\nabla\psi|$. With
the normal velocity $\alpha_\eta:=-\eta/|\nabla\psi|$ that belongs to $\eta$,
\begin{equation}\label{eq:shape-metric}
  \Gz(\varphi,\eta) = \int_\Gamma |\nabla\psi|\,\alpha_\varphi\,\alpha_\eta\ds .
\end{equation}
This is a weighted $L^2$ metric on normal velocities, of the same type as the
curvature-weighted metric used for shape optimization in \cite{Schulz2014}, with the difference
that the weight $|\nabla\psi|$ is not determined by the shape $\Omega_\psi$ but by its level set
function.

By Theorem~\ref{thm:grad}, the function $-g(\chit(\psi))$ represents the derivative of
$J_\tau$ in the metric $G^\tau$. The same holds for $\tau=0$, with the sharp design
$\chi_0(\psi)$ and the limit metric $\Gz$, which sees the density gradient only on the
interface. This needs more than Assumption~\ref{ass:j}: the density gradient is now evaluated on the interface, a set of
measure zero, and moving the interface by $t$ changes the density by a function whose norm in
$L^2(D)$ is only of the order $t^{1/2}$, so that differentiability in $L^2(D)$ does not give a
remainder $o(t)$.

\begin{assumption}\label{ass:gC}
For every density $0\le\rho\le1$ the density gradient $g(\rho)$ is a continuous function on
$\bar D$, and $g$ is Lipschitz continuous as a mapping from the densities, with the norm of
$L^2(D)$, into $C(\bar D)$:
\begin{equation}\label{eq:g-lip-C}
  \|g(\rho')-g(\rho)\|_{C(\bar D)} \le C\,\|\rho'-\rho\|_{L^2(D)}\qquad\text{for all densities }\rho,\rho' .
\end{equation}
\end{assumption}

This assumption holds for the problem of Section~\ref{sec:model}. Special cases of the
derivative formula of the next theorem are known: \cite[Lemma~5.2]{Amstutz2011OMS} proves it
for a source identification problem in two dimensions and for continuously
differentiable $\varphi$, and \cite[Theorem~3]{Laurain2018} for shape differentiable
objectives and smooth $\psi$ and $\varphi$. The theorem states it under
Assumption~\ref{ass:gC} for continuous $\varphi$, and it reads the formula in the limit
metric.

\begin{theorem}\label{cor:shape}
Let Assumption~\ref{ass:gC} hold. Under the assumptions of Theorem~\ref{thm:limit} let
$\rho=\chi_0(\psi)$ and $\varphi\in C(\bar D)$. Then $J_0(\psi):=j(\chi_0(\psi))$ has the
directional derivative
\[
  dJ_0(\psi)[\varphi] = -\int_\Gamma\frac{g(\rho)\,\varphi}{|\nabla\psi|}\ds = \Gz(-g(\rho),\varphi) .
\]
\end{theorem}

\begin{proof}
Let $\delta_t:=\chi_0(\psi+t\varphi)-\chi_0(\psi)$ be the change of the design. It takes the
values $-1$, $0$, $1$ and vanishes outside the layer
$\{x\in D:\ |\psi(x)|\le|t|\,\|\varphi\|_{L^\infty}\}$ around $\Gamma$, so
$\|\delta_t\|_{L^1}=\|\delta_t\|_{L^2}^2=O(t)$. For every continuous function $v$,
\[
  \frac1t\int_D\delta_t\,v\dx \;\longrightarrow\; -\int_\Gamma\frac{v\,\varphi}{|\nabla\psi|}\ds
  \qquad\text{for }t\to0 .
\]
This is the derivative of the volume integral $\int_{\Omega_\psi}v\dx$ with respect to the level
set function; for smooth $\psi$ and $\varphi$ it is contained in
\cite[Lemma~5.2]{Amstutz2011OMS} and \cite[Theorem~3]{Laurain2018}, and for continuous
$\varphi$ it follows from the coarea formula as in the proof of Theorem~\ref{thm:limit}, applied to the layer between $\Gamma$ and the zero set of $\psi+t\varphi$, and dominated convergence.
Since $\rho+\vartheta\delta_t$ is a density for $0\le\vartheta\le1$, integrating the derivative
of $j$ along this segment and using \eqref{eq:g-lip-C} gives
\[
  \Bigl|j(\rho+\delta_t)-j(\rho)-\int_D g(\rho)\,\delta_t\dx\Bigr|
  \le C\,\|\delta_t\|_{L^2}\,\|\delta_t\|_{L^1} = O(|t|^{3/2}) .
\]
The limit above with $v=g(\rho)$ gives the formula.
\end{proof}

In our interpretation, the weight $1/|\nabla\psi|$ in the formulas of
\cite{Amstutz2011OMS,Laurain2018} is the weight of the limit metric. With the normal velocity
$\alpha_\varphi=-\varphi/|\nabla\psi|$ the theorem reads
$dJ_0(\psi)[\varphi]=\int_\Gamma g(\rho)\,\alpha_\varphi\ds$: on the interface, $g(\rho)$ is the integrand
of the shape derivative, and $-g(\rho)$, that is, the normal velocity $g(\rho)/|\nabla\psi|$, is
the shape gradient in the metric \eqref{eq:shape-metric}.

\paragraph{The topological derivative.}
Away from the interface the density gradient is the topological derivative. Let
$\rho=\chi_0(\psi)$ and let $B$ be a small ball around a point $x$, contained in the void.
Filling $B$ with material changes the density by the characteristic function $1_B$. The
estimate at the end of the proof of Theorem~\ref{cor:shape}, with $1_B$ in place of $\delta_t$, and the
continuity of $g(\rho)$ give
\[
  j(\rho+1_B)-j(\rho) = \int_B g(\rho)\dx + O(|B|^{3/2}) = g(\rho)(x)\,|B| + o(|B|) .
\]
So under Assumption~\ref{ass:gC} the topological derivative of $j$, as a function of the density, exists at $x$ and is $g(\rho)(x)$; it is the change of the objective per volume for a small inclusion. At a point of the
material, where a hole is created, it is $-g(\rho)(x)$ by the same argument with $-1_B$. The
function $g(\rho)$ on all of $D$ is thus the topological derivative with the sign changed in
the material. This is the direction with which the method of Amstutz and Andr\"a updates the
level set function \cite{AmstutzAndrae2006}.

The limit metric $\Gz$ does not see these values: the gradient with respect to $\Gz$ is
determined only on the interface, and for $\tau=0$ a change of $\psi$ away from the interface
has no effect until $\psi$ changes sign, which creates a hole or an island
\cite{Amstutz2011OMS,Laurain2018}. For $\tau>0$ the gradient $-g(\chit(\psi))$ of
Theorem~\ref{thm:grad} is defined on all of $D$, and by \eqref{eq:g-lip-C}
\[
  \bigl\|g(\chit(\psi))-g(\chi_0(\psi))\bigr\|_{C(\bar D)} \le C\,\|\chit(\psi)-\chi_0(\psi)\|_{L^2(D)}
  \;\longrightarrow\; 0\qquad\text{for }\tau\to0 ,
\]
if the zero set of $\psi$ has measure zero; the convergence in $L^2(D)$ on the right was
shown after Definition~\ref{def:chi}. In this sense the negative gradients
$g(\chit(\psi))$ of Theorem~\ref{thm:grad} converge uniformly to $g(\chi_0(\psi))$, the
topological derivative with the sign changed in the material.

\section{Gradient and Newton methods in the metric $G^\tau$}\label{sec:methods}

We now look at two iterations in the metric $G^\tau$: the gradient method and
Newton's method. Table~\ref{tab:methods} shows what they are for $\tau>0$ and for $\tau=0$; this
section fills its entries one by one.

\begin{table}[ht]
\centering\footnotesize
\renewcommand{\arraystretch}{1.25}
\begin{tabular}{@{}p{0.21\textwidth}p{0.13\textwidth}p{0.30\textwidth}p{0.27\textwidth}@{}}
\toprule
iteration in the metric $G^\tau$ & based on & $\tau>0$ & $\tau=0$\\
\midrule
gradient step \eqref{eq:gd-J} for $J_\tau$ & Theorem~\ref{thm:grad} &
  mirror descent, SiMPL \cite{KeithKimLazarovSurowiec2025} &
  \multirow{2}{=}{Amstutz--Andr\"a \cite{AmstutzAndrae2006} (Theorem~\ref{prop:aa});
  $t_k=1$ in \eqref{eq:gd-Phi}: threshold method of C\'ea--Gioan--Michel
  \cite{CeaGioanMichel1973}}\\[3.5ex]
gradient step \eqref{eq:gd-Phi} for $\Phi_\tau$ & Corollary~\ref{cor:gradPhi} &
  damped fixed point iteration for \eqref{eq:path} & \\[3.5ex]
Newton step \eqref{eq:newton} for the conditions \eqref{eq:path} & Theorem~\ref{thm:newton} &
  Newton path method (Section~\ref{sec:impl}); the same equation with other smoothings, solved
  by Newton's method in the density: \cite{Amstutz2010Newton,AmstutzLaurain2013} &
  Newton method of \cite{WachsmuthWachsmuth2025signum} (Remark~\ref{rem:newton})\\
\bottomrule
\end{tabular}
\caption{Methods of topology optimization as gradient and Newton methods in the metric
$G^\tau$. For $\tau=0$ the two gradient steps coincide up to the scaling of $\psi$ and the parametrization of the step length.}
\label{tab:methods}
\end{table}
 A step along the negative gradient of the objective violates the volume
constraint. All methods of this section keep the iterates feasible: every step determines,
together with the new iterate $\psi^{k+1}$, a multiplier $\lambda^{k+1}$ of the volume
constraint. This rests on the following fact. For a function
$\varphi\in L^\infty(D)$ and $\tau>0$, the volume $\int_D\chit(\varphi+a\one)\dx$ is a continuous
and strictly decreasing function of the number $a\in\R$ with the limits $|D|$ and $0$. So
there is exactly one $a$ for which the volume is $V$. We call the passage from $\varphi$ to
$\varphi+a\one$ the \emph{volume correction}, as in the SiMPL method
\cite[Algorithm~1]{KeithKimLazarovSurowiec2025}. It is one scalar equation, which is solved by
Newton's method and needs no evaluation of $j$ (Section~\ref{sec:impl}). Adding $a\one$ means
adding a multiple of the constraint gradient \eqref{eq:gradc}. In a gradient step with step
length $t_k$ from an iterate $\psi^k$ to $\psi^{k+1}$ we write $a=t_k\,\lambda^{k+1}$: the step
then goes along the negative gradient of $J_\tau+\lambda^{k+1}c$. For $\tau=0$ the volume is still nonincreasing in
$a$, but it need not be continuous or strictly decreasing. If the level sets of $\varphi$ have
measure zero, a value $a$ with the volume $V$ exists, and it is unique up to an interval on
which the design does not change.

\subsection{Gradient methods}\label{sec:gradmeth}

We consider two gradient methods, one for each of the functions $J_\tau$ and $\Phi_\tau$.
The
iterates are level set functions $\psi^k$, $k=0,1,2,\dots$, with the densities
$\rho^k:=\chit(\psi^k)$. Step $k$ has the step length $t_k>0$, goes from $\psi^k$ to $\psi^{k+1}$ and determines the
multiplier $\lambda^{k+1}$ by the volume correction. For
$J_\tau$ the step is $\psi^k-t_k\,\grad(J_\tau+\lambda^{k+1}c)(\psi^k)$, that is, by
Theorem~\ref{thm:grad} and equation~\eqref{eq:gradc},
\begin{equation}\label{eq:gd-J}
  \psi^{k+1} = \psi^k + t_k\,\bigl(g(\rho^k) + \lambda^{k+1}\one\bigr) .
\end{equation}
For $\Phi_\tau$ the step is $\psi^k-t_k\,\grad(\Phi_\tau+\lambda^{k+1}c)(\psi^k)$, that is,
by Corollary~\ref{cor:gradPhi},
\begin{equation}\label{eq:gd-Phi}
  \psi^{k+1} = (1-t_k)\,\psi^k + t_k\,\bigl(g(\rho^k) + \lambda^{k+1}\one\bigr) .
\end{equation}
The step \eqref{eq:gd-Phi} is the damped fixed point iteration for the stationarity condition
in \eqref{eq:path}.

\paragraph{Mirror descent.}
Mirror descent \cite{BeckTeboulle2003} with the entropy $E$ is a first order method for
problems with bounds such as $0\le\rho\le1$. It
does not update the density itself. It updates an unbounded auxiliary variable, usually
denoted by $s$, from which the density is recovered by $\rho=1/(1+e^{-s})$, so that the bounds
hold for every $s$. A comparison with Definition~\ref{def:chi} shows that
\[
  s = -\psi/\tau :
\]
the auxiliary variable of mirror descent is the level set function, up to the factor
$-1/\tau$. In this paper the letter $s$ always denotes this rescaled level set function. One
step of mirror descent with the step length $\alpha_k>0$ is
\[
    s^{k+1} = s^k - \alpha_k\,\bigl(g(\rho^k) + \lambda^{k+1}\one\bigr),\qquad \rho^{k+1} = \frac{1}{1+e^{-s^{k+1}}} ,
\]
where the multiplier $\lambda^{k+1}$ restores the volume. Multiplied by $-\tau$, this is the
gradient step \eqref{eq:gd-J} with $t_k=\alpha_k\tau$ and the same multiplier. So the gradient
method for $J_\tau$ in the metric $G^\tau$ is mirror descent. It was introduced to topology
optimization as the SiMPL method \cite{KeithKimLazarovSurowiec2025}. Mirror descent itself
has no sharp case: the variable $s=-\psi/\tau$ and the step length $\alpha_k=t_k/\tau$ are not
defined for $\tau=0$. The step \eqref{eq:gd-J} has a sharp case, since it is written in $\psi$: $\chi_0$ takes the
place of $\chit$. For a fixed step length $t_k$ and $\tau\to0$ it corresponds to mirror descent
steps whose step length $\alpha_k=t_k/\tau$ tends to infinity.

Mirror descent is usually defined by a subproblem, which also explains the multiplier: the
density $\rho^{k+1}$ minimizes $\int_D g(\rho^k)\,\rho\dx$ plus $1/\alpha_k$ times the Bregman
distance of the entropy between $\rho$ and $\rho^k$ over the densities with the volume $V$
\cite{BeckTeboulle2003}. The step above together with the volume constraint is the optimality
system of this strictly convex problem, so $\lambda^{k+1}$ is the Lagrange multiplier of the
constraint in the subproblem, not an update of $\lambda^k$.

\paragraph{The level set method of Amstutz and Andr\"a.}
The method of \cite{AmstutzAndrae2006} works with sharp designs $\rho^k=\chi_0(\psi^k)$. Its
direction is the topological derivative with the sign changed in the material, that is, the
density gradient $g(\rho^k)$ at the sharp design (Section~\ref{sec:sharp}). The method keeps
level set functions $\psi^k$ on the unit sphere of $L^2(D)$, $\|\psi^k\|_{L^2}=1$, and updates
\begin{equation}\label{eq:aa}
  \psi^{k+1} = \frac{1}{\sin\theta_k}\Bigl[\sin\bigl((1-\kappa_k)\theta_k\bigr)\,\psi^k
     + \sin(\kappa_k\theta_k)\,\frac{g(\rho^k)+\lambda^{k+1}\one}{\|g(\rho^k)+\lambda^{k+1}\one\|_{L^2}}\Bigr],
\end{equation}
where $\theta_k$ is the angle between $\psi^k$ and $g(\rho^k)+\lambda^{k+1}\one$ in $L^2(D)$ and
$\kappa_k\in(0,1]$ is found by a line search. The multiplier $\lambda^{k+1}$ is a number for
which the new design $\chi_0(\psi^{k+1})$ has the volume $V$. It is found by the root search of Section~\ref{sec:disc}. This is our way to include the volume
constraint; in \cite{AmstutzAndrae2006} the volume enters the objective with a fixed
multiplier. The iteration stops when $\theta_k$ is small: if the angle vanishes for some number $\lambda$,
that is, if $\psi^k=a\,(g(\rho^k)+\lambda\one)$ with a number $a>0$, then $\psi^k/a$ satisfies the
stationarity condition in \eqref{eq:path} with $\tau=0$.

\begin{theorem}\label{prop:aa}
Let $\tau=0$, $0<\theta_k<\pi$ and $\kappa_k\in(0,1)$, and let $\lambda^{k+1}$ be a multiplier of
the step \eqref{eq:aa}. Define $t_k\in(0,1)$ by
\[
  \frac{t_k}{1-t_k} = \frac{\sin(\kappa_k\theta_k)}{\sin((1-\kappa_k)\theta_k)\,\|g(\rho^k)+\lambda^{k+1}\one\|_{L^2}} .
\]
Then the step \eqref{eq:gd-Phi}, with $\chi_0$ in place of $\chit$, with this $t_k$ and the same
$\lambda^{k+1}$, produces the same design as the step \eqref{eq:aa}. The same holds for the
step \eqref{eq:gd-J} with the step length $t_k/(1-t_k)$ instead of $t_k$. Conversely, every
step \eqref{eq:gd-Phi} with $0<t_k<1$ arises in this way from exactly one $\kappa_k\in(0,1)$.
\end{theorem}

\begin{proof}
For $\tau=0$ the design $\chi_0(\psi)$ does not change if $\psi$ is multiplied by a positive
number. By the definition of $t_k$, the step \eqref{eq:aa} is a positive multiple of
\[
  \psi^k+\frac{t_k}{1-t_k}\,\bigl(g(\rho^k)+\lambda^{k+1}\one\bigr) ,
\]
which is the step \eqref{eq:gd-J} with the step length $t_k/(1-t_k)$, and $(1-t_k)$ times
this function is the step \eqref{eq:gd-Phi}.
The converse holds because $\kappa\mapsto\sin(\kappa\theta_k)/\sin((1-\kappa)\theta_k)$ is an
increasing bijection from $(0,1)$ onto $(0,\infty)$.
\end{proof}

So the sphere carries no geometry of its own; it only fixes the scaling of $\psi$, which does
not affect the design $\chi_0(\psi)$ (cf.\ \cite{Amstutz2011OMS}).

\paragraph{The threshold method of C\'ea, Gioan and Michel.}
In \cite{CeaGioanMichel1973}, the oldest method of Table~\ref{tab:methods}, the unknown is the
set of material itself. The method solves the optimality condition \eqref{eq:opt-sharp} by
fixed point iteration: $\rho^{k+1}=\chi_0(\psi^{k+1})$ with
$\psi^{k+1}=g(\rho^k)+\lambda^{k+1}\one$, where $\lambda^{k+1}$ gives the new set the volume
$V$. This is the step \eqref{eq:gd-Phi} with $t_k=1$ in the sharp case and corresponds to
$\kappa_k=1$ in \eqref{eq:aa}: $\psi^k$ is forgotten, whereas the method of Amstutz and Andr\"a
keeps a part of it.

\paragraph{Descent.}
For the sharp methods descent is enforced by a line search without a guaranteed step length.
For mirror descent, descent for small steps was shown in \cite{KeithKimLazarovSurowiec2025}. Here it follows in two lines. By \eqref{eq:g-lip-C}, $g$ is Lipschitz continuous in $L^2(D)$ with a constant $L$, so that
$j(\rho^{k+1})\le j(\rho^k)+\int_D g(\rho^k)(\rho^{k+1}-\rho^k)\dx+\frac L2\|\rho^{k+1}-\rho^k\|_{L^2}^2$.
Since the logistic function has a slope of at most $1/4$, we have $(s^{k+1}-s^k)(\rho^{k+1}-\rho^k)\ge4(\rho^{k+1}-\rho^k)^2$ pointwise. With the step and $\int_D(\rho^{k+1}-\rho^k)\dx=0$ this gives
$j(\rho^{k+1})\le j(\rho^k)-(4/\alpha_k-L/2)\,\|\rho^{k+1}-\rho^k\|_{L^2}^2$, hence descent for $\alpha_k<8/L$, and no increase for $\alpha_k=8/L$, for every $\tau$. In the step length $t_k=\alpha_k\tau$ of the level set function this bound shrinks to zero with $\tau$.

\subsection{Newton's method}\label{sec:newton}

The first order necessary optimality conditions \eqref{eq:path} are a system of equations for
the unknowns $(\psi,\lambda)$. We apply Newton's method to it. This requires the derivative of
the density gradient. We assume from now on that $j$ is twice continuously differentiable. As the
density gradient $g(\rho)$ represents the first derivative of $j$ in the scalar product of
$L^2(D)$, an operator $H(\rho)$ represents the second derivative:
\[
  d^2j(\rho)[\delta,\delta'] =: \int_D \delta'\,H(\rho)\delta\dx \qquad\text{for all }\delta,\delta'\in L^2(D) .
\]
We call $H$ the \emph{density Hessian}.
We assume in addition that $H(\rho)$ maps $L^2(D)$ continuously into $L^\infty(D)$ and that $g$
is differentiable as a mapping into $L^\infty(D)$, as is the case for the problem of Section~\ref{sec:model}. By
\eqref{eq:dchi},
\[
  \frac{d}{dt}\Big|_{t=0}\Bigl(\psi+t\varphi-g\bigl(\chit(\psi+t\varphi)\bigr)\Bigr)
  = \varphi + H(\rho)\bigl[\omt(\psi)\varphi\bigr] =: N_\tau(\psi)\varphi .
\]
At an iterate $(\psi^k,\lambda^k)$ with the density $\rho^k=\chit(\psi^k)$, the Newton step
$(\delta\psi,\delta\lambda)$ solves the linearized optimality conditions
\begin{equation}\label{eq:newton}
    N_\tau(\psi^k)\,\delta\psi - \delta\lambda\,\one = -\bigl(\psi^k-g(\rho^k)-\lambda^k\one\bigr),\qquad
  G^\tau_{\psi^k}(\one,\delta\psi) = \int_D\rho^k\dx - V ,
\end{equation}
and the new multiplier is $\lambda^{k+1}:=\lambda^k+\delta\lambda$. The second equation is
the linearization of the constraint $c(\psi)=0$ at $\psi^k$ by \eqref{eq:dchi}; its right-hand
side vanishes if $\psi^k$ is feasible. Neither $\delta\psi$ nor $\lambda^{k+1}$ depends on
$\lambda^k$. Newton's method
for \eqref{eq:path} would take $\psi^k+\delta\psi$ as the next iterate, which satisfies the
volume constraint only to first order. As in the gradient methods we keep the iterates
feasible: $\psi^{k+1}$ is the volume correction of $\psi^k+\delta\psi$.

Whether this system can be solved, and by which iterative method, depends on the properties
of the operator $N_\tau(\psi)$ in the metric $G^\tau$.

\begin{theorem}\label{thm:newton}
Let $\tau>0$ and $\psi\in L^\infty(D)$, $\rho=\chit(\psi)$.
\begin{enumerate}
\item $N_\tau(\psi)$ is self-adjoint with respect to $\G$, and
  \[\G(\varphi,N_\tau(\psi)\varphi)=\G(\varphi,\varphi)+d^2j(\rho)[\omt(\psi)\varphi,\omt(\psi)\varphi].\]
\item If $d^2j(\rho)$ is positive semidefinite, then $\G(\varphi,N_\tau(\psi)\varphi)\ge\G(\varphi,\varphi)$ and the Newton system \eqref{eq:newton} at the iterate $\psi^k=\psi$ has a unique solution.
\end{enumerate}
\end{theorem}

\begin{proof}
(1) $\G(\eta,H(\rho)[\omt\varphi])=\int_D(\omt\eta)\,H(\rho)[\omt\varphi]\dx$ is symmetric in
$\varphi$ and $\eta$ since $H(\rho)$ is self-adjoint in $L^2(D)$.
(2) The inequality follows from (1). We write $\rho$, $\lambda$ for $\rho^k$, $\lambda^k$. Let $Z:=\{\varphi\in L^2(D):\G(\varphi,\one)=0\}$, a
closed subspace of $L^2(D)$. The second equation of \eqref{eq:newton} holds if and only if
$\delta\psi=a\one+\varphi$ with $a=(\int_D\rho\dx-V)/\G(\one,\one)$ and $\varphi\in Z$. Testing
the first equation with $\eta\in Z$ removes $\lambda$ and $\delta\lambda$ and gives
\[
  \G\bigl(\eta,N_\tau(\psi)\varphi\bigr) = -\,\G\bigl(\eta,\ \psi-g(\rho)+a\,N_\tau(\psi)\one\bigr)
  \qquad\text{for all }\eta\in Z .
\]
The bilinear form on the left is bounded and, by the inequality, coercive on $Z$, so the
Lax--Milgram lemma gives a unique $\varphi\in Z$. Then
$N_\tau(\psi)\varphi+\psi-g(\rho)+aN_\tau(\psi)\one$ is orthogonal to $Z$ in $\G$, hence a constant function; this
function is $(\lambda+\delta\lambda)\one$. Finally $\varphi\in L^\infty(D)$ by this equation, since
$H(\rho)$ maps into $L^\infty(D)$.
\end{proof}

The system \eqref{eq:newton} is the Newton system of the minimization of $j+\tau E$ in the
density: with the variation $\delta\rho_\varphi:=-\omt(\psi)\varphi$ from \eqref{eq:dchi} and
$\tau h''(\rho)=1/\omt(\psi)$,
\[
  d^2(j+\tau E)(\rho)[\delta\rho_\varphi,\delta\rho_\eta] = \G\bigl(\varphi,N_\tau(\psi)\eta\bigr)
\]
for every $\psi$, and the volume constraint is linear in $\rho$. A Newton step in $\rho$ can
violate the bounds $0\le\rho\le1$; here the step is added to the level set function, where no
bounds have to be respected. In this sense the change of variables acts as a nonlinear
preconditioner, a name used in \cite{Glasner2001} for a change of variables of the same kind
in phase field models.

\paragraph{Solving the Newton system.}
We always keep the iterates feasible, $\int_D\rho\dx=V$, so that the second equation of
\eqref{eq:newton} is $\G(\one,\delta\psi)=0$. On this subspace the system is solved by a
conjugate gradient method in the scalar product $\G$. Products with $N_\tau(\psi)$ are projected
back to the subspace by subtracting their mean with the weight $\omt(\psi)$, which eliminates
$\delta\lambda$. The method needs $N_\tau(\psi)$ only through products $H(\rho)[\omt(\psi)\varphi]$.
If $d^2j(\rho)$ is indefinite, as for the conductivity problem of Section~\ref{sec:model},
part (2) of Theorem~\ref{thm:newton} does not apply: the conjugate gradient method can meet
directions of negative curvature, and a full Newton step need not decrease $\Phi_\tau$. We
therefore bound the step by a trust region $\G(\delta\psi,\delta\psi)\le\tau\Delta^2$. With the
factor $\tau$ the bound reads $\int_D\rho(1-\rho)\,\delta s^2\dx\le\Delta^2$ in the variable
$s=-\psi/\tau$ of mirror descent, so that one radius $\Delta$ is suitable for all $\tau$. After
the step the volume correction is applied. Since $\G(\one,\delta\psi)=0$, the correction is of
second order in $\delta\psi$, as long as $\|\delta\psi\|_{L^\infty}$ is small compared with $\tau$.

\paragraph{The Newton path method.}

For small $\tau$ the solutions of \eqref{eq:path} are nearly sharp, and Newton's method needs a
good starting point. We therefore follow a path of solutions: $\tau$ is decreased step by step,
and for each value \eqref{eq:path} is solved by Newton's method, started from the previous
solution. We call this the \emph{Newton path method}; its details are given in Section~\ref{sec:np}.

The strategy, Newton's method on a smoothed optimality condition with continuation in the
smoothing parameter, is that of
\cite{BertrandEpenoy2002,Amstutz2010Newton,AmstutzLaurain2013} and of interior point methods.
Remark~\ref{rem:newton} relates the method to the sharp Newton method of
\cite{WachsmuthWachsmuth2025signum}.

\begin{remark}[The sharp limit]\label{rem:newton}
By Theorem~\ref{thm:limit}, replacing the weight formally by its
limit gives $N_0(\psi)\varphi=\varphi+H(\rho)[\varphi\,\delta_\Gamma/|\nabla\psi|]$ with the surface
measure $\delta_\Gamma$ of $\Gamma$. After a change of variables this is the operator of the
Newton method of \cite{WachsmuthWachsmuth2025signum}, and the bilinear form $\G$ of our conjugate gradient method and trust region tends formally to theirs, up to the factor $2$. The sharp operator
is defined only if the gradient of the level set function does not vanish on its zero set,
and it is unbounded where this condition degenerates, as at every change of topology; in
\cite{WachsmuthWachsmuth2025signum} a breakdown is reported for solutions that are not of
bang-bang type. For $\tau>0$ the weight $\omt(\psi)$ is bounded by $1/(4\tau)$ at every level
set function.
\end{remark}

\section{The model problem: heat conduction with two materials}\label{sec:model}

We now specify the problem of the computations and check the assumptions of Sections~\ref{sec:riem} and \ref{sec:methods} for it. Let $D=(0,1)^3$. For a heat source $f$, a Dirichlet part $\Gamma_D\subset\partial D$ of the
boundary and a boundary flux $q$, the temperature $u=u(\rho)$ solves
\[
  -\operatorname{div}(\gamma\nabla u) = f\ \text{ in } D,\qquad u=0\ \text{ on }\Gamma_D,\qquad
  \gamma\,\partial_nu = q\ \text{ on }\partial D\setminus\Gamma_D ,
\]
with a conductivity $\gamma=\gamma(\rho)$. The conductivity depends on the design through
\[
  \gamma(\rho) = \gamma_0 + (\gamma_1-\gamma_0)\,\zeta(\Lambda\rho) ,
\]
where $\Lambda$ is a smoothing operator, the filter, and $\zeta:[0,1]\to[0,1]$ is an
interpolation with $\zeta(0)=0$, $\zeta(1)=1$, as in \cite{AmstutzDapognyFerrer2018}; both are
specified below. So the design distributes two materials: a good conductor with the
conductivity $\gamma_1=1$ where $\Lambda\rho=1$, and a poor conductor with the conductivity
$\gamma_0\ll1$ where $\Lambda\rho=0$. The poor conductor can be a second material or stand for
void. We call the ratio $\gamma_0/\gamma_1=\gamma_0$ the contrast; a small value means a high
contrast. The objective is the compliance
\[
  j(\rho) := \int_D f\,u\dx + \int_{\partial D\setminus\Gamma_D}q\,u\ds = \int_D\gamma(\rho)|\nabla u|^2\dx .
\]
The same boundary value problem describes electrical conduction, with the potential $u$ and
the electrical conductivity $\gamma$; the compliance is then the dissipated power, which is
minimized in \cite{HoppePetrovaSchulz2002}.
Since the compliance is the energy of the state, the density gradient needs no adjoint equation. With the adjoint $\Lambda^*$ of $\Lambda$ in $L^2(D)$ it is
\begin{equation}\label{eq:g-cond}
  g(\rho) = -(\gamma_1-\gamma_0)\,\Lambda^*\bigl[\zeta'(\Lambda\rho)\,|\nabla u|^2\bigr] .
\end{equation}
A product with the density Hessian costs one further solve with the same operator:
\begin{equation}\label{eq:H-cond}
  H(\rho)\delta = -(\gamma_1-\gamma_0)\,\Lambda^*\bigl[\zeta''(\Lambda\rho)\,(\Lambda\delta)\,|\nabla u|^2
     + 2\,\zeta'(\Lambda\rho)\,\nabla u\cdot\nabla\dot u\bigr],
\end{equation}
where $\dot u$ vanishes on $\Gamma_D$ and solves
$\int_D\gamma\nabla\dot u\cdot\nabla v\dx=-(\gamma_1-\gamma_0)\int_D\zeta'(\Lambda\rho)(\Lambda\delta)\nabla u\cdot\nabla v\dx$
for all test functions $v$. The density Hessian is indefinite in general.

\paragraph{Interpolation.}
By Section~\ref{sec:sharp} the density gradient is, up to the sign in the material and for every interpolation, the topological derivative of $j$ as a function of the density. The classical topological derivative is another object: the sensitivity of the compliance to a small spherical inclusion of the other material in a body with the two conductivities $\gamma_0$ and $\gamma_1$. We choose $\zeta$ such that, without the filter, the two agree. By \cite{Amstutz2011SMO} this is the case for $d=3$ if
$\zeta(r):=(p(\gamma_0+(\gamma_1-\gamma_0)r)-\gamma_0)/(\gamma_1-\gamma_0)$ with the polynomial
\[
  p(\gamma) := \frac{-\gamma^3+3(\gamma_1+\gamma_0)\gamma^2+2\gamma_1\gamma_0(\gamma_1+\gamma_0)}
                           {(2\gamma_1+\gamma_0)(\gamma_1+2\gamma_0)} .
\]
With a filter the property holds in the limit of a vanishing filter radius
\cite{AmstutzDapognyFerrer2018}.

\paragraph{Filter.}
$\Lambda$ is the convolution with the cone kernel $k(x)=c\,(1-|x|/\varepsilon)_+$, normalized to
integral one, where $\rho$ is extended to a neighborhood of $\bar D$ by reflection at the
faces of the cube. Then $\Lambda$ is self-adjoint, $\Lambda\one=\one$, and the filter preserves the mean
of the density. The radius $\varepsilon$ is a fixed
length, independent of the mesh; we use $\varepsilon=3/64$. With a fixed filter radius
$\Lambda$ is compact, so that $j$ is weakly continuous on the densities and a solution exists
\cite{Bourdin2001}; the radius also prescribes a minimal length scale of the design
\cite{LazarovWangSigmund2016}. The filter is also what makes the assumptions of
Sections~\ref{sec:riem} and \ref{sec:methods} hold. Since $\Lambda$ maps $L^2(D)$ into
$L^\infty(D)$ and $\Lambda^*$ maps $L^1(D)$ into $C(\bar D)$, the objective is smooth on an
$L^2$-neighborhood of the densities, $g(\rho)$ is continuous on $\bar D$, $H(\rho)$ maps $L^2(D)$
compactly into $L^\infty(D)$, and \eqref{eq:g-lip-C} holds with a constant that depends on $\varepsilon$ and $\gamma_0$.

\paragraph{Two load cases.}
Let $\Sigma_a:=\{x\in\bar D:\ x_1=a,\ |x_2-\frac12|\le\frac3{32},\ |x_3-\frac12|\le\frac3{32}\}$ be a square patch on the
face $x_1=a$. We consider two load cases. In the first the load is distributed over the
volume, in the second over a face of the cube.

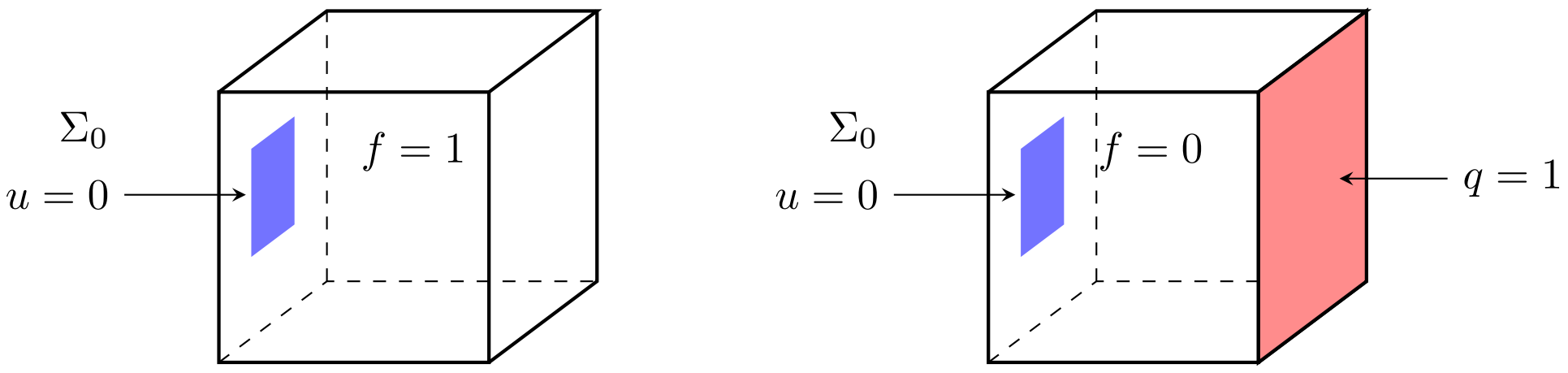
\begin{figure}[ht]
\centering\small
\begin{tikzpicture}[scale=2.2,>=stealth]
  \cubesketch
  \node at (0.72,0.78) {$f=1$};
\end{tikzpicture}\hspace{1.2cm}
\begin{tikzpicture}[scale=2.2,>=stealth]
  \cubesketch
  \fill[red!45] (1,0)--(1.4,0.3)--(1.4,1.3)--(1,1)--cycle;
  \draw[thick] (1,0)--(1.4,0.3)--(1.4,1.3)--(1,1)--cycle;
  \draw[<-] (1.30,0.68)--(1.7,0.68) node[right] {$q=1$};
  \node at (0.6,0.78) {$f=0$};
\end{tikzpicture}
\caption{Heat conduction in the unit cube. Left, case ``sink'': heat source $f=1$ and
Dirichlet patch $\Sigma_0$ on the face $x_1=0$. Right, case ``collector'': no heat source and a
flux of density one through the whole face $x_1=1$. All other parts of the boundary
are insulated.}
\label{fig:cases}
\end{figure}

\emph{Sink} (Figure~\ref{fig:cases}, left). Heat is generated everywhere, $f=1$, $q=0$, and leaves
through $\Gamma_D=\Sigma_0$. The volume is $V=0.3$. This is the problem of cooling a heat
generating body with a limited amount of a good conductor \cite{Bejan1997}, a benchmark
problem of topology optimization
\cite{GersborgHansenBendsoeSigmund2006,MousaviEtAl2026}. Both materials are real here: the
heat is generated in a poorly conducting body, and the good conductor is embedded in it and
leads the heat to the sink.

\emph{Collector} (Figure~\ref{fig:cases}, right). There is no source, $f=0$. A flux of
density $q=1$ enters through the whole face $x_1=1$ ($q=0$ elsewhere) and leaves through
$\Gamma_D=\Sigma_0$. The volume is $V=0.15$. In the electrical reading this is a current
collector: a conductor that connects an electrode surface, the face $x_1=1$, with a terminal, the
patch $\Sigma_0$, and is surrounded by an insulator. Conductors between contacts on the boundary were optimized in two
dimensions in \cite{HoppePetrovaSchulz2002}. 

\paragraph{The role of the contrast.}
We vary the contrast in Section~\ref{sec:num}. Small values are needed for two reasons. If both
materials are real, as in the case ``sink'', the contrast is a property of the materials;
$\gamma_0=10^{-5}$ is used in \cite{MousaviEtAl2026}. If the poor conductor stands for void or
for an insulator, as in the case ``collector'', the experiments of
\cite{BerggrenKasolis2012} for linear elasticity indicate that $\gamma_0\le10^{-4}$ is needed
before the modelling error is below the discretization error.

\section{Implementation}\label{sec:impl}

\subsection{Discretization and linear solver}\label{sec:disc}

The cube is divided into $n^3$ cells of width $h=1/n$. The temperature is discretized by
trilinear finite elements, the density is constant on each cell, and the filter acts on the
cell values by the fast Fourier transform. The discrete density gradient is the derivative of
the discrete objective with respect to the cell value divided by the cell volume, so that
the discrete analogues of \eqref{eq:g-cond} and \eqref{eq:H-cond} are the exact derivatives of
the discrete objective.
The meshes are chosen such that the filter radius covers at least six cells,
$\varepsilon\ge6h$. With fewer cells the filter does not resolve the length scale it is meant
to prescribe.

All linear systems have the stiffness operator of the current conductivity. They are solved by
the conjugate gradient method, preconditioned with one geometric multigrid V-cycle; we call
this the \emph{linear solver}. The state equation is solved, starting from the previous state,
until the product of the residual with the preconditioned residual is below $10^{-13}$ times
the compliance. \emph{We measure the cost of all methods in steps of the preconditioned conjugate
gradient method}, summed over all linear systems, and call them V-cycles, since each step
applies one. The additional V-cycle for the initial residual of each solve is not counted;
with it the counts of the Newton path method would be about $1.5$ times and those of the
method of Amstutz and Andr\"a about $1.2$ times higher. The wall-clock times in
Section~\ref{sec:num} contain everything.

\paragraph{The V-cycle.}
The meshes are coarsened by the factor two down to $4^3$ cells, where the system is solved
directly. The transfer is trilinear. On a coarse mesh the operator is the stiffness operator
of the conductivity averaged over the eight cells of the finer mesh. The smoother, applied once before and once after the coarse grid correction, is the Chebyshev iteration of degree two for the operator scaled by its diagonal, on the interval $[\sigma/8,\sigma]$, where $\sigma$ is the largest eigenvalue of the element matrix scaled by its diagonal, an upper bound for that of the scaled operator.

\paragraph{Volume correction.}
The volume correction of Section~\ref{sec:methods} is solved by Newton's method in $a$,
started at $a=0$ and safeguarded by a bracketing method. For $\tau=0$, in the method of
Amstutz and Andr\"a, the volume is computed from cut cells and is only piecewise smooth;
there we use the secant method with bracketing.

\paragraph{Implementation on a graphics processor.}
No stiffness matrix is assembled: on every level of the multigrid hierarchy except the coarsest the operator is applied cell by cell from the conductivity. The V-cycles and the complete solves with the density Hessian run in single precision
on the graphics processor of a laptop computer (Apple M5 Max with $128$ gigabytes of memory), programmed with the library MLX and a kernel in the Metal shading language. For the state equation only the preconditioner runs there: the conjugate gradient
iteration itself and the evaluation of the density gradient are carried out in double precision
on the central processor, so that the state has the accuracy stated above. Both methods use the same
solver on the same computer, so that their wall-clock times can be compared. A run on the
mesh $256^3$ needs about $25$ gigabytes of memory.

\subsection{The method of Amstutz and Andr\"a}

We follow \cite{AmstutzAndrae2006,Amstutz2011OMS}. The level set function $\psi$ lives in
the nodes of the mesh. The design is the volume fraction of $\Omega_\psi$ in each cell,
computed from the nodal values on six tetrahedra per cell. The conductivity is $\gamma(\rho)$
with the same filter and interpolation as in Section~\ref{sec:model}; a cell cut by the
interface thus has an intermediate conductivity. The density gradient is averaged from the cells to the nodes, and the scalar product of level set functions is the $L^2$ product with the trapezoidal rule in the nodes. The step is \eqref{eq:aa}, where for each trial value of $\kappa$ the multiplier
$\lambda$ is determined such that the new design has the volume $V$; this is a scalar root
finding problem that needs no state solve. The line search is the one of
\cite{Amstutz2011OMS}: the first trial is $\kappa=1$ in the first iteration and
$\min(1,1.5\,\kappa_{\rm old})$ later, and $\kappa$ is halved until the objective does not increase.
In \cite{AmstutzAndrae2006} the iteration stops when the angle $\theta$ is below a tolerance.
On a fixed mesh $\theta$ does not tend to zero in general, so we stop when $\theta$ is below
$10^{-3}$ degrees or when the line search fails, that is, when $\kappa<10^{-10}$.

\subsection{The Newton path method}\label{sec:np}

The level set function $\psi$ and the density are constant on each cell. In the code the
unknown is $s=-\psi/\tau$, which only rescales $\psi$; we describe the method in $\psi$. The method
proceeds in \emph{stages}: in one stage the optimality conditions \eqref{eq:path} are solved for
one fixed value of $\tau$ by Newton's method; then $\tau$ is reduced, and the next stage starts from the result. Altogether there are four nested iterations: the stages, the Newton iterations of a stage, the conjugate gradient iteration for each Newton system, and the linear solver of Section~\ref{sec:disc} for each of its steps and for each state equation.

\paragraph{Starting designs.}
For large $\tau$ the entropy dominates, and the solution of \eqref{eq:path} is close to the
homogeneous density $\rho\equiv V/|D|$, from which we start. To study the dependence on the
start we also use other starting designs $\rho_{\rm start}$ with values strictly between $0$
and $1$ and the volume $V$. Such a design is far from a solution of \eqref{eq:path} for the first value of $\tau$. For them we therefore replace the entropy by the relative entropy with
respect to $\rho_{\rm start}$, that is, we subtract $\int_D s_{\rm start}\,\rho\dx$ with
$s_{\rm start}:=\ln(\rho_{\rm start}/(1-\rho_{\rm start}))$ from $E(\rho)$. Then $\psi-g(\rho)$ is
replaced by
\[
  r_\tau(\psi) := \psi - g\bigl(\chit(\psi)\bigr) + \tau\,s_{\rm start}
\]
in \eqref{eq:path} and \eqref{eq:newton}, the operator $N_\tau(\psi)$ does not change, and the
iteration starts at $\psi=-\tau\,s_{\rm start}$, that is, at the density $\rho_{\rm start}$. The
additional term vanishes for $\tau\to0$ and is a constant for the homogeneous starting design.
When $\tau$ is reduced by the factor $\beta$ of \eqref{eq:tau-seq} below, we keep the function
$\psi+\tau s_{\rm start}$, which equals $g(\rho)+\lambda\one$ at a solution, and apply the volume
correction.

\paragraph{The sequence of values of $\tau$.}
For a density $\rho$ let $\hat g$ be the mean of $g(\rho)$ with the weight $\rho(1-\rho)$, that
is, the mean in the metric $G^\tau$, and
\[
  \hat\tau(\rho) := |D|^{-1/2}\,\|g(\rho)-\hat g\,\one\|_{L^2(D)}
\]
the root mean square of the density gradient minus this mean. This number depends on the
design and sets the scale of $\tau$ for it. At a solution we have $\psi+\tau s_{\rm start}-\lambda\one=g(\rho)$; if $\tau$ has the size of the variation of
$g(\rho)$, then $s=-\psi/\tau$ varies by order one, and the density is not yet sharp. We therefore
start with $\tau_0:=\hat\tau(\rho_{\rm start})$. From stage to stage $\tau$ is reduced by a
constant factor $\beta>1$: stage $i$ uses
\begin{equation}\label{eq:tau-seq}
  \tau_i := \tau_0\,\beta^{\,1-i},\qquad i=1,2,\dots
\end{equation}
This is the usual reduction of a barrier parameter by a fixed factor. We use $\beta=2$. In our experiments larger factors led to worse local minima in the case ``sink''; the branching of the design takes place at intermediate values of $\tau$.

\paragraph{Rounding and the end of the path.}
A density is rounded to a design with the values $0$ and $1$ and the volume $V$ by setting the
cells with the largest values of $\rho$ to one. Since $\chit$ is decreasing, these are the
cells with the smallest values of $\psi$: the rounded design is $\chi_0(\psi+a\one)$ with the
number $a$ that gives the volume $V$, that is, the sharp design of the level set function
after the volume correction for $\tau=0$. So the rounded density and the level set of $\psi$
describe the same set, up to this shift of the level. The path ends when a further reduction of
$\tau$ no longer improves the rounded design. Let
\[
    \mu_{\rm grey} := \frac{1}{|D|}\int_D 4\rho\,(1-\rho)\dx
\]
be the grey fraction of the density at the end of a stage. As soon as $\mu_{\rm grey}\le0.1$, the density is
rounded after each stage and the objective $j^{\rm r}_i$ of the rounded design is computed,
which costs one solution of the state equation. The path ends with the first stage $i$ for
which
\begin{equation}\label{eq:stop}
  j^{\rm r}_{i-1}-j^{\rm r}_i \le 10^{-3}\,|j^{\rm r}_i| ,
\end{equation}
and the better of the last two rounded designs is the result. 

\paragraph{One stage: Newton's method for fixed $\tau$.}
The merit function is $\Phi_\tau$, with the relative entropy of the previous paragraphs. In each Newton iteration the system \eqref{eq:newton} is
solved approximately by the conjugate gradient method of Section~\ref{sec:newton} in the
Steihaug--Toint form \cite{Steihaug1983}, the \emph{Newton--CG iteration}. The multiplier is
eliminated: with $\lambda:=\G(r_\tau(\psi),\one)/\G(\one,\one)$ the right-hand side of
\eqref{eq:newton} is orthogonal to $\one$ in $\G$, and the iteration stays in the null space
$\G(\one,\delta\psi)=0$. It stops after at most $40$ steps, when its residual, measured in the norm of $\G$, is reduced by the factor $0.1$, when a direction of negative curvature is found, or when the boundary of
the trust region $\G(\delta\psi,\delta\psi)\le\tau\Delta^2$ is reached. Each of its steps needs
one product \eqref{eq:H-cond}, that is, one call of the linear solver, for which a relative
accuracy of $0.1$ suffices. The step is followed by the volume correction and is accepted if
$\Phi_\tau$ decreases by at least $10^{-4}$ times the reduction $-m(\delta\psi)$ predicted by
the model
\[
  m(\delta\psi) := \G\bigl(r_\tau(\psi),\delta\psi\bigr)+\tfrac12\,\G\bigl(\delta\psi,N_\tau(\psi)\delta\psi\bigr) ;
\]
the rules for the radius $\Delta$ are stated in Algorithm~\ref{alg:np} in the appendix. A stage ends after 25 accepted Newton steps, after twelve rejected steps in a row, or when
\[
  \frac{1}{|D|}\int_D\bigl|\rho-\chit\bigl(g(\rho)+\tilde\lambda\one-\tau s_{\rm start}\bigr)\bigr|\dx\le10^{-4},
\]
where $\tilde\lambda$ gives the density $\chit(g(\rho)+\tilde\lambda\one-\tau s_{\rm start})$ the
volume $V$. This is the residual of the stationarity condition, written in the density; it is bounded by one and needs no scaling. We say that a stage converges if it ends by this criterion. The Newton iterations reported in Section~\ref{sec:num} are the accepted steps; the V-cycles include those of rejected steps.

\section{Numerical results}\label{sec:num}

The computations answer the question for which problems the Newton path method is cheaper
than the level set method of Amstutz and Andr\"a. In three dimensions we compare with this
method only. Section~\ref{sec:num-contrast} treats the benchmark of the literature, the case
``sink'', and Section~\ref{sec:num-flux} the main example, the current collector. Each
configuration was computed once. A convex test problem in two dimensions comes first.

\paragraph{A convex test.}
For convex objectives the Newton system is uniquely solvable (Theorem~\ref{thm:newton}) and
the path is unique (Section~\ref{sec:grad}). To see the methods of Table~\ref{tab:methods} in this case we use the two-dimensional
source identification problem of \cite{Amstutz2011OMS}, $j(\rho)=\frac12\|S\rho-y_d\|_{L^2(D)}^2$,
where $S$ solves the Poisson equation with homogeneous Dirichlet conditions on $D=(-1,1)\times(0,1)$, with $y_d=0.05+0.1\sin(\pi x_1)\sin(\pi x_2)$ and $V=0.3\,|D|$, discretized by finite differences with the mesh width $1/512$. Mirror descent starts from the homogeneous design $\rho_{\rm hom}$, the other two methods from the level set function $g(\rho_{\rm hom})$, shifted to the volume $V$. The path starts with $\tau$ equal to half the range of $g(\rho_{\rm hom})$ and halves it. No trust region is used: the Newton steps are computed by the conjugate gradient method to a relative residual of $10^{-2}$ and damped only by a residual test, and a stage ends when the residual of \eqref{eq:path} is below $10^{-2}\tau$ in the maximum norm. The error is measured against the value of the path at $\tau=10^{-13}$. A relative error of $10^{-8}$ is reached after $122$ Poisson solves by the Newton path method, measured after each Newton iteration, and after about $8\,000$ by mirror descent with the step length $\alpha_k=8/L$, the largest one for which the inequality of Section~\ref{sec:gradmeth} excludes an increase.
The method of Amstutz and Andr\"a needs $25$ solves to reach the error $2.7\cdot10^{-6}$, below which its sharp designs do not get; down to this error it is the cheapest.

\subsection{Heat conduction, case ``sink''}\label{sec:num-contrast}

The case ``sink'' has its load in the whole volume. We consider it on the mesh $128^3$ with the filter radius
$\varepsilon=3/64$, that is six cells, for contrasts from $10^{-1}$ to $10^{-6}$. The Newton
path method starts from the homogeneous design and from the random design~1 below. The method of
Amstutz and Andr\"a needs a sharp starting design and starts from the random designs 1 and 2.

\paragraph{Random starting designs.}
A random design is made from a smooth random field $z$: the sum of the functions
$a_k\cos(\pi k\cdot x+\varphi_k)$ over the $k\in\{0,\dots,4\}^3$ with Euclidean norm $0<|k|\le4$, with
standard normal coefficients $a_k$ and phases $\varphi_k$ uniformly distributed in $[0,2\pi]$,
divided by $(\frac12\sum_k a_k^2)^{1/2}$, so that its variance is about one. The Newton path method starts from the density
$\rho=1/(1+e^{-1.5z-a})$ with $z$ at the cell centres, where the constant $a$ is determined by the volume constraint
$\int_D\rho\dx=V$. The method of Amstutz and Andr\"a starts from the level set function
$\psi^0=b-z$ in the nodes, where $b$ is chosen such that the set $\{x\in D:\ z(x)>b\}$ has the volume $V$. The two fields, ``random~1'' and ``random~2'', are drawn with the generator PCG64 of NumPy with the seeds $101$ and $102$: first all $a_k$, then all $\varphi_k$, with $k$ in lexicographic order.

\paragraph{End of the runs and target.}
The Newton path method ends with the criterion \eqref{eq:stop}. The method of Amstutz and
Andr\"a ends as described in Section~\ref{sec:impl} or after a budget of $60\,000$ V-cycles.
For each contrast we fix a common target value, $0.1\,\%$ above the lower of the two final
values of the method of Amstutz and Andr\"a, and count the V-cycles until the objective first
falls below it; for the Newton path method the objective is checked at the end of each
stage, and the count includes the state solves for the rounded designs. All these values are
objectives before rounding: for the method of Amstutz and Andr\"a at the density of volume
fractions, for the Newton path method at the density $\chit(\psi)$. Table~\ref{tab:contrast}
shows the cost.

\begin{table}[ht]
\centering\footnotesize\setlength{\tabcolsep}{4pt}
\begin{tabular}{@{}lcccccc@{}}
\toprule
  & \multicolumn{2}{c}{Amstutz--Andr\"a} & \multicolumn{4}{c}{Newton path method}\\
 & \multicolumn{2}{c}{\emph{random 1 / random 2}} & \multicolumn{4}{c}{\emph{homogeneous / random 1}}\\
 & \multicolumn{2}{c}{until target} & \multicolumn{2}{c}{until target} & \multicolumn{2}{c}{whole run}\\
$\gamma_0$ & V-cycles & seconds & V-cycles & seconds & V-cycles & Newton it.\\
\midrule
$10^{-1}$ & $156$ / $175$ & $4$ / $4$ & $727$ / $1\,453$ & $21$ / $41$ & $727$ / $1\,453$ & $59$ / $103$\\
$10^{-2}$ & $4\,772$ / $4\,608$ & $117$ / $116$ & $2\,596$ / $3\,281$ & $67$ / $84$ & $3\,141$ / $3\,281$ & $167$ / $198$\\
$10^{-3}$ & $15\,180$ / $15\,750$ & $336$ / $350$ & $2\,709$ / $3\,757$ & $66$ / $91$ & $4\,318$ / $5\,068$ & $200$ / $252$\\
$10^{-4}$ & $43\,084$ / $47\,976$ & $1\,058$ / $1\,193$ & $3\,053$ / $3\,522$ & $75$ / $84$ & $6\,399$ / $5\,444$ & $272$ / $323$\\
$10^{-5}$ & $40\,854$ / $54\,285$ & $1\,063$ / $1\,410$ & $3\,008$ / $3\,638$ & $73$ / $86$ & $7\,631$ / $6\,410$ & $296$ / $349$\\
$10^{-6}$ & $53\,791$ / $41\,013$ & $1\,420$ / $1\,109$ & $2\,865$ / $4\,268$ & $70$ / $101$ & $6\,940$ / $7\,419$ & $296$ / $349$\\
\bottomrule
\end{tabular}
\caption{Case ``sink'', mesh $128^3$: cost of the two methods in V-cycles and in seconds of
wall-clock time. Each entry lists two runs, from the two starting designs named in the head, in this order. The target is the value of the objective that is
$0.1\,\%$ above the lower final value of the method of Amstutz and Andr\"a; ``until target''
counts until a run first falls below it. The cost of the method of Amstutz and Andr\"a grows by a factor of about $270$ up to
$\gamma_0=10^{-4}$; that of the Newton path method to the target grows by less than a third
from $10^{-2}$ on.}
\label{tab:contrast}
\end{table}

At $\gamma_0=10^{-1}$ the method of Amstutz and Andr\"a is four to nine times cheaper. From
$10^{-2}$ on the Newton path method is cheaper: $1.4$ to $1.8$ times at $10^{-2}$, four to six
times at $10^{-3}$ and ten to nineteen times for $\gamma_0\le10^{-4}$.
The method of Amstutz and Andr\"a ends by its angle
criterion at $10^{-1}$, by a failed line search at $10^{-2}$ and with the budget from $10^{-3}$
on; the median of the step parameter $\kappa_k$ of \eqref{eq:aa}, which its line search accepts, is $0.45$, $0.1$, $0.015$ and $0.0007$ for
$\gamma_0=10^{-1},\dots,10^{-4}$ and $0.0004$ to $0.0005$ for smaller $\gamma_0$. For $\gamma_0\le10^{-4}$ its objective still decreases by
$0.2\,\%$ in the second half of the budget. The counts of the method of Amstutz and Andr\"a therefore depend on the budget: with a larger budget its final value would be lower, the target with it, and the count to the target higher. For the collector this is checked in Section~\ref{sec:num-flux}. A
complete Newton path run costs $4\,300$ to $7\,600$ V-cycles for $\gamma_0\le10^{-3}$; it has $16$
to $22$ stages, of which $6$ to $12$ end at the bound of $25$ Newton iterations.

At $\gamma_0=10^{-1}$ and $10^{-2}$ the final values of the two methods before rounding agree
up to $0.04\,\%$. From $10^{-3}$ on those of the Newton path method are lower in all pairs of
runs, by $0.07$ to $0.1\,\%$ at $10^{-3}$ and by $0.3$ to $0.5\,\%$ for $\gamma_0\le10^{-4}$. Rounding changes the values of the Newton path method by less than $0.05\,\%$, and those of the method of Amstutz and Andr\"a by less than $0.05\,\%$ for $\gamma_0\ge10^{-3}$; for $\gamma_0\le10^{-4}$ it raises them by $0.1$ to $0.5\,\%$.

\begin{figure}[ht]
\centering
\includegraphics[width=0.72\textwidth]{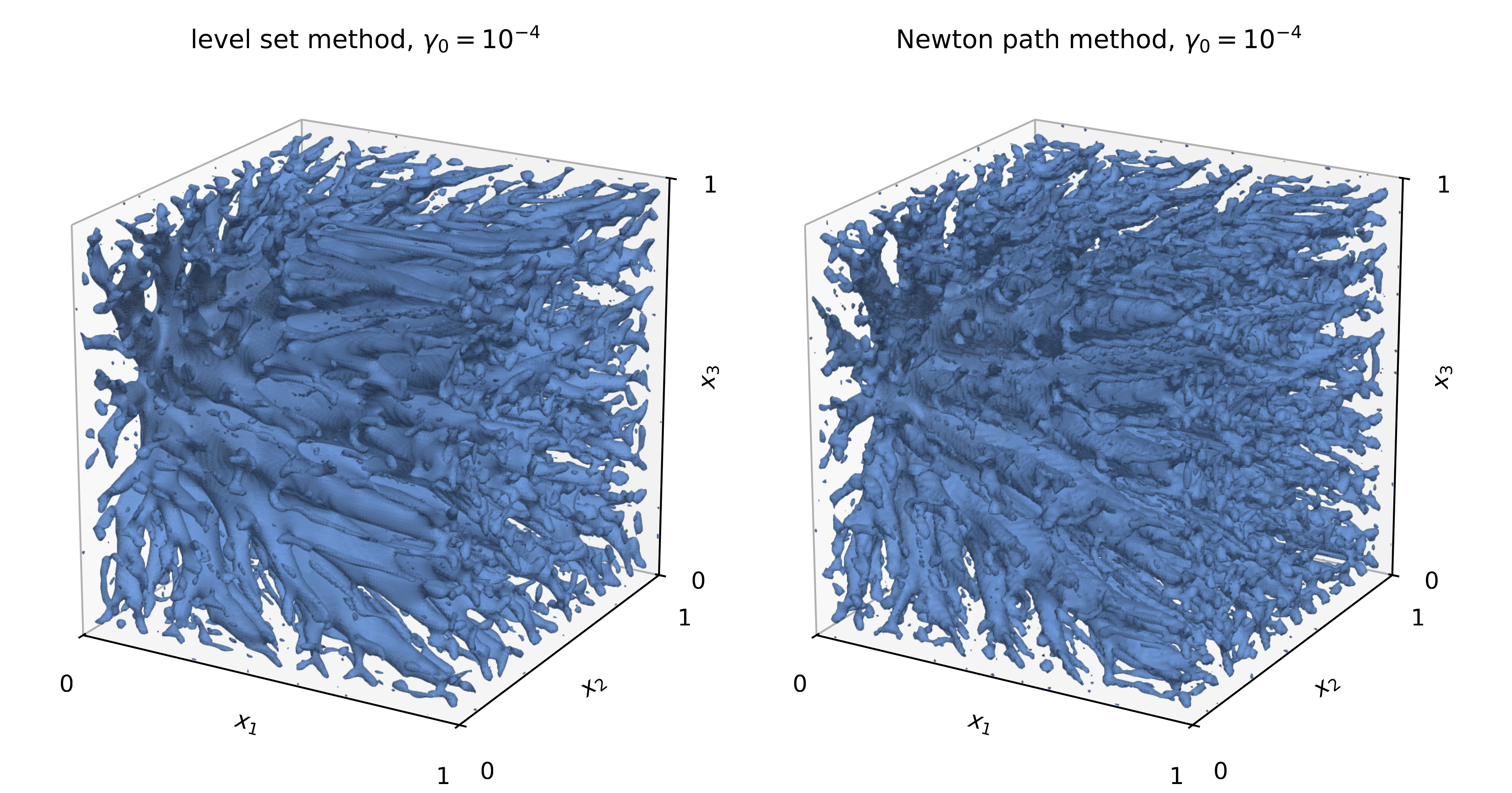}
\caption{Case ``sink'', mesh $128^3$, $\gamma_0=10^{-4}$: level set $\rho=\frac12$ of the
final density of the method of Amstutz and Andr\"a (left) and of the Newton path method
(right), both from the same random field. Both methods compute trees of the same kind.}
\label{fig:designs}
\end{figure}

Figure~\ref{fig:designs} shows the final densities of both methods from the same random
starting design for $\gamma_0=10^{-4}$. Both are trees with the root at the patch $\Sigma_0$,
as in \cite{BurgerDirkerMeyer2013}; for $\gamma_0=10^{-2}$ the trees have fewer and thicker
branches. Both densities contain pieces which are not connected to the tree; this is possible because heat
is generated everywhere, also in the poor conductor, and an inclusion of the good conductor
collects it locally.

\begin{table}[!ht]
\centering\footnotesize
\setlength{\tabcolsep}{4pt}
\begin{tabular}{@{}llrrrrrrrr@{}}
\toprule
 & & \multicolumn{2}{c}{Newton iterations} & \multicolumn{2}{c}{V-cycles} & \multicolumn{2}{c}{objective on $256^3$} & \multicolumn{2}{c}{seconds}\\
$\gamma_0$ & start & $128^3$ & $256^3$ & $128^3$ & $256^3$ & $128^3$ & $256^3$ & $128^3$ & $256^3$\\
\midrule
$10^{-2}$ & homogeneous & 167 & 147 & 3141 & 3056 & 2.5640 & 2.5632 & 80 & 580\\
          & random      & 198 & 197 & 3281 & 3364 & 2.5652 & 2.5643 & 84 & 627\\
$10^{-4}$ & homogeneous & 272 & 271 & 6399 & 6532 & 2.7250 & 2.7244 & 155 & 1179\\
          & random      & 323 & 324 & 5444 & 5720 & 2.7270 & 2.7263 & 133 & 1014\\
$10^{-5}$ & homogeneous & 296 & 293 & 7631 & 7671 & 2.7278 & 2.7272 & 187 & 1396\\
          & random      & 349 & 349 & 6410 & 6810 & 2.7300 & 2.7288 & 156 & 1224\\
\bottomrule
\end{tabular}
\caption{Case ``sink'', Newton path method, $\varepsilon=3/64$: complete runs on two meshes.
The number of Newton iterations is nearly the same on both. The columns ``objective'' show
the objective of the final densities of both meshes before rounding, evaluated on the mesh
$256^3$, the columns ``seconds'' the wall-clock time of the run.}
\label{tab:mesh}
\end{table}

\paragraph{Finer mesh.}
Table~\ref{tab:mesh} compares the Newton path method on the meshes $128^3$ and $256^3$ for
the fixed filter radius $\varepsilon=3/64$, which is six and twelve cells. All other settings
are unchanged. The number of stages is the same on both meshes in all six pairs of runs, and
the largest number of V-cycles of a state solve differs by at most two. The numbers of
Newton iterations differ by at most $1\,\%$, except for $\gamma_0=10^{-2}$ from the homogeneous
design, where the finer mesh needs $12\,\%$ fewer. For $\gamma_0=10^{-4}$ and $10^{-5}$ nine to
twelve stages end at the bound of $25$ Newton iterations on both meshes, so that these counts
are partly fixed by the bound. The total number of V-cycles changes by $-3$ to $+6\,\%$.
The wall-clock time of a run, divided by its number of V-cycles, is about $0.025$ seconds on the mesh $128^3$ and $0.18$ seconds on the mesh $256^3$ with its $1.7\cdot10^7$ cells, on the computer described in Section~\ref{sec:disc}; the time grows slightly less than the number of unknowns.

The values of the objective on the two meshes differ by $0.8\,\%$. Evaluated on the mesh
$256^3$, with each cell value copied to the eight cells it contains, the designs of the two
meshes differ by less than $0.05\,\%$; the difference is therefore mainly a discretization
error.

\subsection{Heat conduction, case ``collector''}\label{sec:num-flux}

The current collector is our main example. The poor conductor stands for an insulator here,
so that a small $\gamma_0$ is required by the model (Section~\ref{sec:model}), and the load is
distributed over a face and not over the volume. All settings are those of
Section~\ref{sec:num-contrast}. Table~\ref{tab:collector} shows the cost.

\begin{table}[ht]
\centering\footnotesize\setlength{\tabcolsep}{4pt}
\begin{tabular}{@{}lcccccc@{}}
\toprule
  & \multicolumn{2}{c}{Amstutz--Andr\"a} & \multicolumn{4}{c}{Newton path method}\\
 & \multicolumn{2}{c}{\emph{random 1 / random 2}} & \multicolumn{4}{c}{\emph{homogeneous / random 1}}\\
 & \multicolumn{2}{c}{until target} & \multicolumn{2}{c}{until target} & \multicolumn{2}{c}{whole run}\\
$\gamma_0$ & V-cycles & seconds & V-cycles & seconds & V-cycles & Newton it.\\
\midrule
$10^{-1}$ & $5\,454$ / $8\,073$ & $152$ / $231$ & $715$ / $1\,995$ & $18$ / $54$ & $715$ / $1\,995$ & $50$ / $149$\\
$10^{-2}$ & $28\,825$ / -- & $809$ / -- & $1\,336$ / $3\,554$ & $31$ / $87$ & $1\,571$ / $4\,598$ & $75$ / $235$\\
$10^{-3}$ & $39\,317$ / -- & $1\,065$ / -- & $1\,453$ / $5\,356$ & $34$ / $127$ & $1\,695$ / $6\,480$ & $81$ / $276$\\
$10^{-4}$ & $43\,301$ / -- & $1\,136$ / -- & $1\,359$ / $4\,988$ & $31$ / $110$ & $1\,708$ / $6\,980$ & $83$ / $286$\\
$10^{-5}$ & $49\,469$ / -- & $1\,229$ / -- & $1\,425$ / $5\,512$ & $34$ / $130$ & $1\,766$ / $6\,767$ & $87$ / $281$\\
$10^{-6}$ & $38\,240$ / -- & $955$ / -- & $1\,433$ / $4\,786$ & $35$ / $108$ & $1\,805$ / $6\,681$ & $87$ / $289$\\
\bottomrule
\end{tabular}
\caption{Case ``collector'', mesh $128^3$: cost of the two methods; columns, starting designs
and target as in Table~\ref{tab:contrast}. A dash means that the target is not reached
within the budget of $60\,000$ V-cycles. The Newton path method is cheaper for all contrasts,
and from the homogeneous design its cost to the target hardly depends on the contrast for
$\gamma_0\le10^{-2}$.}
\label{tab:collector}
\end{table}

The Newton path method reaches the target with three to eight times fewer V-cycles at
$\gamma_0=10^{-1}$ and with seven to thirty-five times fewer for $\gamma_0\le10^{-2}$, compared
with the better run of the method of Amstutz and Andr\"a; the other run of that method does
not reach the target for $\gamma_0\le10^{-2}$ and ends $0.4$ to $0.9\,\%$ above the first.
From the homogeneous design the cost of the Newton path method to the target changes by less
than a tenth between $\gamma_0=10^{-2}$ and $10^{-6}$, and all stages converge. From the random
design the cost is $2.7$ to $3.9$ times higher, and four to seven of the $13$ to $24$ stages
end at the bound of $25$ Newton iterations. Of the twelve runs of the method of Amstutz and
Andr\"a eleven end with the budget. The step parameter $\kappa_k$ has a median of $0.05$ at $\gamma_0=10^{-1}$ and of $0.007$ to $0.01$ for
the other contrasts. For $\gamma_0\le10^{-2}$ its objective still decreases by $0.1$ to
$1\,\%$ in the second half of the budget, so that its counts depend on the budget, as in Section~\ref{sec:num-contrast}.
To see how much, we repeated its two runs for $\gamma_0=10^{-4}$ with a budget of $240\,000$ V-cycles. Both runs then end at
the same value up to $10^{-6}$, which is $0.08\,\%$ below the lower final value with the budget of $60\,000$; one of them stops by a failed line search after
$228\,000$ V-cycles, the other with the budget. The target defined by this value is reached after $54\,000$ and $230\,000$ V-cycles. The Newton path method reaches it at the end of the same stage as the former target, so that its counts in
Table~\ref{tab:collector} do not change.

At $\gamma_0=10^{-1}$ the final values of the Newton path method before rounding are higher
than that of the better run of the method of Amstutz and Andr\"a by $0.02$ and $0.09\,\%$.
For $\gamma_0\le10^{-2}$ they are lower, by $0.1\,\%$ at $10^{-2}$ and by $0.5\,\%$ at
$10^{-6}$. After rounding the values agree up to $0.03\,\%$ at $10^{-2}$, and those of the
Newton path method are lower by $0.1$ to $0.4\,\%$ for $\gamma_0\le10^{-3}$.

\paragraph{Concentrated load.}
As a control we computed the same problem with the inflow $q=1$ on the patch
$\Sigma_1$ only and the volume $V=0.144$, for $\gamma_0=10^{-2}$ and $10^{-4}$. The design is then a
straight bar, the rounded values of the two methods agree to four digits, and a complete run
takes $380$ to $540$ V-cycles with the method of Amstutz and Andr\"a and $550$ to $1\,120$ with
the Newton path method, for both contrasts. So the method of Amstutz and Andr\"a is cheaper
for a concentrated load and becomes slow when the load is distributed over a face.

\paragraph{Finer mesh.}
On the mesh $256^3$, for $\gamma_0=10^{-4}$, the Newton path method needs the same number of
stages as on the mesh $128^3$: from the homogeneous design $88$ instead of $83$ Newton
iterations and $1\,780$ instead of $1\,708$ V-cycles, from the random design $276$ instead of
$286$ Newton iterations and $7\,675$ instead of $6\,980$ V-cycles. The runs take $314$ and $1\,373$
seconds, against $41$ and $157$ on the mesh $128^3$. The objective is higher by $0.2\,\%$;
evaluated on the mesh $256^3$ as in Section~\ref{sec:num-contrast}, the designs of the two
meshes differ by $0.09$ and $0.05\,\%$.

\begin{figure}[!ht]
\centering
\includegraphics[width=0.86\textwidth]{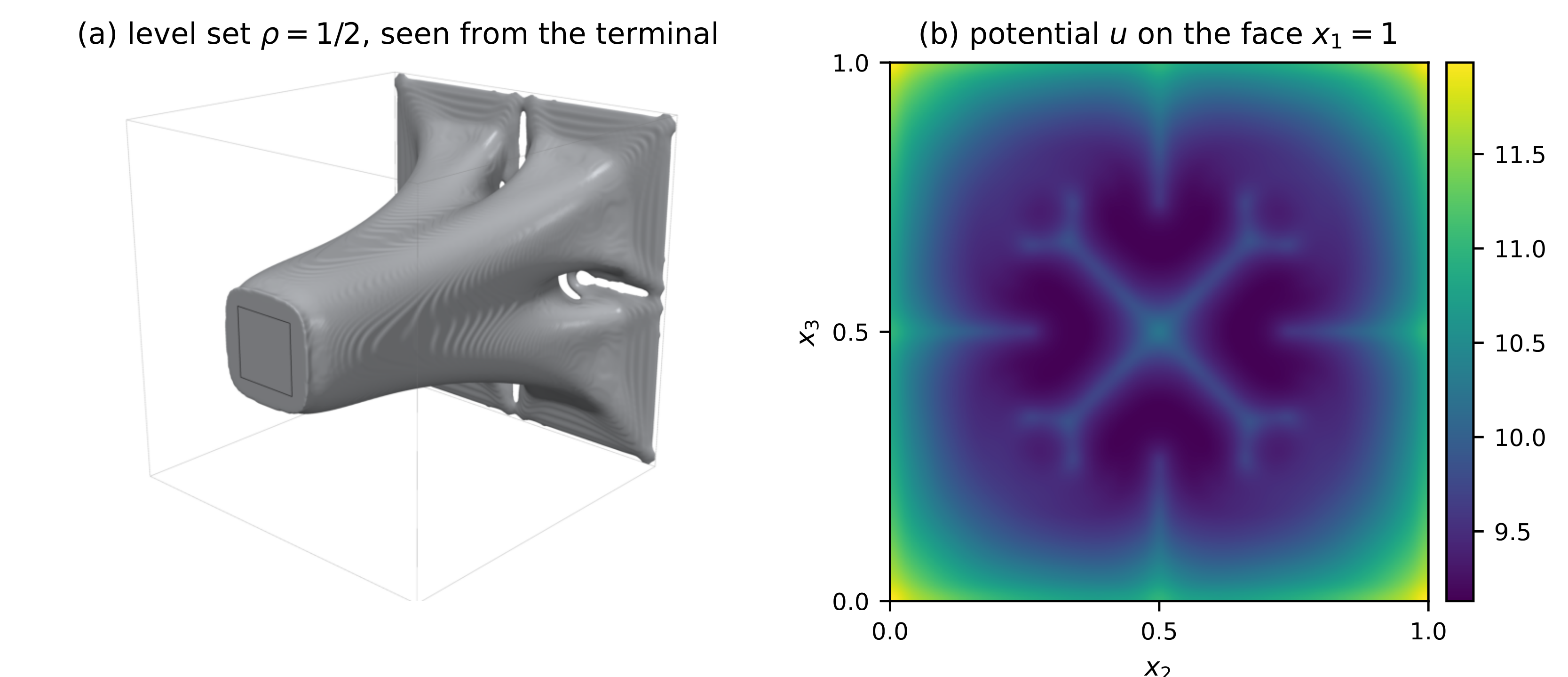}
\caption{Case ``collector'', mesh $256^3$, $\gamma_0=10^{-4}$, Newton path method from the
homogeneous design. (a) The design is a hollow horn from the terminal to a plate on the face
of the inflow. (b) The potential on this face is lowest along a closed curve, the foot of the
horn.}
\label{fig:collector}
\end{figure}

\paragraph{The design.}
Both methods compute a design of the same kind: a hollow horn that widens from the terminal
to a plate on the face of the inflow (Figure~\ref{fig:collector}, from the mesh $256^3$). Since $q=1$ on a face of area one, the objective is the mean of the potential $u$
on this face; the potential lies between $9.1$ and $12.0$ there, and its minimum is attained
along a closed curve, the foot of the horn. We read the design as follows: a shell has the
same cross section as a solid bar and therefore the same resistance along the horn, but it
meets the plate along a closed curve and not on a small patch, which shortens the paths of
the current in the thin plate. The design is not unique in its details: from the random
design the foot has a different shape and the horn is open on one side, while the objective
differs by less than $0.04\,\%$. Closed shells in place of frames are known from stiffness optimization in three dimensions \cite{SigmundAageAndreassen2016}, and branched collecting patterns from the electrodes of solar cells \cite{GuptaLangelaarBarinkVanKeulen2015}. The width of the bays of the foot is of the size of the
filter radius, so that these details depend on the filter.

\section{Conclusions}\label{sec:concl}

Topology optimization has methods for sharp sets and methods for densities, methods of first
and of second order, and they are usually developed apart from each other. The aim of this
paper was to look at them from one place: the space of level set functions, with a Riemannian
metric that depends on the width of the transition between material and void.

From there the paper shows three things. First, the gradient with respect to this metric is,
up to the sign, the density gradient on the whole domain, and the gradient method is mirror
descent (Sections~\ref{sec:grad} and \ref{sec:gradmeth}). Second, when the transition becomes
sharp, the metric becomes a metric on the normal velocities of the interface, as in shape
optimization, the gradients tend, up to the sign, to the topological derivative, and the gradient steps
produce the designs of the level set method of Amstutz and Andr\"a (Sections~\ref{sec:sharp}
and \ref{sec:gradmeth}, Table~\ref{tab:methods}). Third, Newton's method for the optimality
conditions in the same setting, followed along a decreasing width of the transition, is a
second order method whose unknown is a level set function (Sections~\ref{sec:newton} and
\ref{sec:np}).

For heat conduction in three dimensions this Newton path method is cheaper than the level
set method when the load is distributed: for a load in the whole volume from the contrast
$10^{-2}$ on, where its cost to reach a common value of the objective hardly grows with the
contrast while that of the level set method grows by more than two orders of magnitude
(Section~\ref{sec:num-contrast}), and for a current collector with the load on a face for
all contrasts tested (Section~\ref{sec:num-flux}). On a finer mesh it needs nearly the same
number of Newton iterations. The linear solves ran on the graphics processor of a laptop computer; a complete run on the mesh with $256^3$ cells takes at most $23$ minutes. For a
load in the volume with low contrast and for a concentrated load the level set method remains the cheaper one. These findings rest on one class of problems, two starting designs and one run for each configuration; for nonconvex objectives a convergence theory of the path method is open.

We see this setting as a starting point. It asks of a problem only a density gradient and a
density Hessian, so that elasticity, flow and designs with several materials can be
approached in the same way. Its sharp limit is a metric of shape optimization. This suggests
one Riemannian framework for changes of shape and changes of topology, in which the methods
of shape optimization, including those of second order, and the level set methods of
topology optimization are two views of one iteration. The relation to bang-bang control
indicates that optimal control and topology optimization can share their Newton methods. And
a second order method that computes a design with millions of unknowns in minutes on a
laptop computer may change how such methods are used: as a tool with which many load cases,
materials and constraints are explored, and not only one design is computed.

\bmhead{Acknowledgements}
During the preparation of this work, the author used Claude Code (Anthropic) to assist in
code development, evaluation and running of the computations, to search and check the
literature, to check proofs, and to edit the text. The
author checked the code, the results and the text and takes full responsibility for the
content.
\ifdefined\rtdeclarations\rtdeclarations\fi

\appendix
\section{The Newton path algorithm}\label{app:alg}

\begin{algorithm}[H]
\footnotesize
\begin{tabbing}
\quad\=\quad\=\quad\=\quad\=\kill
\textbf{input:} starting design $\rho_{\rm start}$, factor $\beta$\\
$s_{\rm start}\leftarrow\ln\bigl(\rho_{\rm start}/(1-\rho_{\rm start})\bigr)$\\
solve the state equation for $\rho_{\rm start}$\\
$\tau\leftarrow\hat\tau(\rho_{\rm start})$\\
$\psi\leftarrow-\tau\,s_{\rm start}$\\
$\Delta\leftarrow1$\\
$j^{\rm r}_{\rm old}\leftarrow\infty$\\
\textbf{repeat} \quad(stages)\\
\> $n\leftarrow0$ \quad(accepted Newton steps of the stage)\\
\> \textbf{repeat}\\
\>\> $\rho\leftarrow\chit(\psi)$\\
\>\> $r\leftarrow\psi-g(\rho)+\tau\,s_{\rm start}$\\
\>\> \textbf{if} the stopping criterion of the stage holds \textbf{then}\\
\>\>\> \textbf{exit} the loop\\
\>\> \textbf{end if}\\
\>\> $\lambda\leftarrow\G(r,\one)/\G(\one,\one)$\\
\>\> $\delta\psi\leftarrow$ trust region step for \eqref{eq:newton} with the radius $\Delta$ \quad(Newton--CG iteration)\\
\>\> $\tilde\psi\leftarrow$ volume correction of $\psi+\delta\psi$\\
\>\> solve the state equation for $\chit(\tilde\psi)$\\
\>\> $\sigma\leftarrow\bigl(\Phi_\tau(\psi)-\Phi_\tau(\tilde\psi)\bigr)/\bigl(-m(\delta\psi)\bigr)$ \quad(actual by predicted reduction)\\
\>\> \textbf{if} $\sigma<0.25$ \textbf{then}\\
\>\>\> $\Delta\leftarrow\frac14\,\bigl(\G(\delta\psi,\delta\psi)/\tau\bigr)^{1/2}$\\
\>\> \textbf{else if} $\sigma>0.75$ and the step is on the boundary of the trust region \textbf{then}\\
\>\>\> $\Delta\leftarrow\min(2\Delta,4)$\\
\>\> \textbf{end if}\\
\>\> \textbf{if} $\sigma>10^{-4}$ \textbf{then}\\
\>\>\> $\psi\leftarrow\tilde\psi$\\
\>\>\> $n\leftarrow n+1$\\
\>\> \textbf{end if}\\
\> \textbf{until} $n=25$ or twelve steps in a row were rejected\\
\> $\rho\leftarrow\chit(\psi)$\\
\> \textbf{if} the grey fraction $\mu_{\rm grey}$ of $\rho$ is at most $0.1$ \textbf{then}\\
\>\> $\rho^{\rm r}\leftarrow$ rounding of $\rho$\\
\>\> solve the state equation for $\rho^{\rm r}$\\
\>\> \textbf{if} $j^{\rm r}_{\rm old}-j(\rho^{\rm r})\le10^{-3}\,|j(\rho^{\rm r})|$ \textbf{then}\\
\>\>\> \textbf{exit} the loop over the stages\\
\>\> \textbf{end if}\\
\>\> $\rho^{\rm r}_{\rm old}\leftarrow\rho^{\rm r}$\\
\>\> $j^{\rm r}_{\rm old}\leftarrow j(\rho^{\rm r})$\\
\> \textbf{end if}\\
\> $\psi\leftarrow\psi+(\tau-\tau/\beta)\,s_{\rm start}$\\
\> $\tau\leftarrow\tau/\beta$\\
\> $\psi\leftarrow$ volume correction of $\psi$\\
\> solve the state equation for $\chit(\psi)$\\
\textbf{end repeat}\\
\textbf{output:} the better of the designs $\rho^{\rm r}$ and $\rho^{\rm r}_{\rm old}$
\end{tabbing}
\caption{The Newton path method in the form used in Section~\ref{sec:num}.}\label{alg:np}
\end{algorithm}

\clearpage

\small
\let\oldthebibliography\thebibliography
\renewcommand{\thebibliography}[1]{\oldthebibliography{#1}\setlength{\itemsep}{1pt}\setlength{\parskip}{0pt}}

\end{document}